\documentclass[12pt,twoside,reqno]{amsart}

\usepackage{amsmath,amsthm,amscd,amssymb,mathrsfs,graphicx,amsfonts,mathrsfs}
\usepackage{amsfonts}
\usepackage{amssymb,enumerate}
\usepackage{amsthm}
\usepackage[all]{xy}
\usepackage{makecell}
\usepackage{tikz}
\usetikzlibrary{arrows}
\usepackage{hyperref}
\allowdisplaybreaks[4] \footskip=12pt
\renewcommand{\uppercasenonmath}[1]{}

\makeatletter
\renewcommand{\section}{\@startsection{section}{1}%
  \z@{.7\linespacing\@plus\linespacing}{.5\linespacing}%
  {\normalfont\large\bfseries}}
\renewcommand{\subsection}{\@startsection{subsection}{2}%
  \z@{.5\linespacing\@plus.7\linespacing}{.3\linespacing}%
  {\normalfont\normalsize\bfseries}}
\makeatother
\numberwithin{equation}{section} \theoremstyle{plain}
\newtheorem*{thm*}{Main Theorem}
\newtheorem{thm}{Theorem}[section]
\newtheorem{cor}[thm]{Corollary}
\newtheorem*{cor*}{Corollary}
\newtheorem{lem}[thm]{Lemma}
\newtheorem*{lem*}{Lemma}
\newtheorem{fact}[thm]{Fact}
\newtheorem*{fact*}{Fact}

\newtheorem*{nota*}{Notation}
\newtheorem{prop}[thm]{Proposition}
\newtheorem*{prop*}{Proposition}
\newtheorem{rem}[thm]{Remark}
\newtheorem*{rem*}{Remark}

\newtheorem*{observation*}{Observation}
\newtheorem{exa}[thm]{Example}
\newtheorem*{exa*}{Example}
\newtheorem{df}[thm]{Definition}
\newtheorem*{df*}{Definition}

\newtheorem*{conj*}{Conjecture}

\newcommand{\ideal}[1]{\mathfrak{#1}}
\newcommand{\m}{\ideal{m}}

\newcommand{\R}{\mathcal{R}}

\newcommand{\Ker}{\operatorname{Ker}}

\renewcommand{\geq}{\geqslant}
\renewcommand{\leq}{\leqslant}
\renewcommand{\ker}{\Ker}

\begin{document}
\footnote[0]{$^{\ast}$Corresponding author}
\begin{center}
{\large  \bf Gorenstein  injective objects over cleft coextensions}

\vspace{0.5cm}  Wenjing Chen$^{\ast,1,2}$, Junjie Zhang$^{1}$, Yongzhen Wu$^{1}$\\
%\bigskip
1 College of Mathematics and Statistics, Northwest Normal University, Lanzhou 730070,
Gansu, China\\
2 Gansu Provincial Research Center for Basic Disciplines of Mathematics and Statistics, Lanzhou 730070, Gansu, China\\
E-mail addresses: chenwj@nwnu.edu.cn, 17797575425@163.com, wyz2990@163.com
\end{center}

\bigskip
\centerline { \textsc{Abstract}}
%\bigskip
\leftskip10truemm \rightskip10truemm \noindent
We investigate the preservation and characterization of Gorenstein injective objects under cleft coextensions of abelian categories. We introduce the notion of a cocompatible cleft coextension and establish sufficient conditions for cocompatibility in terms of the coperfectness and nilpotency of the associated endofunctor $\mathrm{F}$. For a cocompatible cleft coextension $(\mathcal{B},\mathcal{A},i,e,r)$, we show that the right adjoints $p$ and $r$ of $i$ and $e$, respectively, preserve Gorenstein injective objects and that $r$ also reflects Gorenstein injectivity. Our main result relates Gorenstein injectivity in $\mathcal{A}$ to an exactness condition in $\mathcal{B}$. More precisely, for each object $X$ of $\mathcal{A}$, we construct a canonical complex $e(X)\rightarrow \mathrm{F}(e(X))\rightarrow \mathrm{F}^2(e(X))$. Under the cocompatibility assumption, we prove that Gorenstein injectivity of $X$ implies both Gorenstein injectivity of $p(X)$ and exactness of this complex at $\mathrm{F}(e(X))$.
When the associated natural transformation $\zeta:\mathrm{F}\rightarrow \mathrm{F}^2$ is zero, these two conditions are also sufficient. We apply our results to $\theta$-extension rings and obtain characterizations of Gorenstein injective modules over trivial extension rings, Morita rings with zero bimodule homomorphisms, and formal triangular matrix rings. For formal triangular matrix rings, we construct explicit examples of cocompatible cleft coextensions and describe the corresponding Gorenstein injective modules. Finally, using polynomial rings, we show that the nilpotency of $\mathrm{F}$ is not necessary for cocompatibility and that the assumption $\zeta=0$ cannot, in general, be omitted from the converse of our main result.
\leftskip0truemm \rightskip0truemm
\bigskip

\section{Introduction}
Gorenstein homological algebra has developed into an important research area in relative homological algebra and representation theory. Its origins can be traced back to the work of Auslander and Bridger, who introduced the notion of G-dimension for finitely generated modules over Noetherian rings in \cite{MAMB-1969}. Subsequently, Enochs and Jenda extended this theory to arbitrary rings in \cite{EEE-1995}, introducing the notions of Gorenstein projective and Gorenstein injective modules. As natural generalizations of classical projective and injective modules, Gorenstein projective and Gorenstein injective modules provide important tools for studying homological problems and have further contributed to the development of various Gorenstein homological dimensions and related categorical theories. One of the central problems in this area is to characterize Gorenstein projective and Gorenstein injective modules over a given ring, particularly when the ring arises from a ring extension or a matrix construction.

In recent years, considerable progress has been made in the study of Gorenstein homological properties over various classes of special rings, including formal triangular matrix rings, Morita rings with zero bimodule homomorphisms, trivial extension rings, and polynomial rings. For instance, Zhang introduced the notion of a compatible bimodule and used it to characterize finitely generated Gorenstein projective modules over triangular matrix artin algebras in \cite{PZ-2013}. Mao introduced the notions of generalized compatible and generalized cocompatible bimodules and used them to characterize Gorenstein projective, injective and flat modules over trivial extension rings under suitable conditions in \cite{LXM0-2025}. He then applied these results to Morita rings with zero bimodule homomorphisms. Mao subsequently studied Gorenstein projective, injective and flat modules over polynomial rings and obtained bounds on the corresponding Gorenstein homological dimensions in \cite{LXM1-2026}.

The studies reviewed above indicate that Gorenstein homological properties of modules over extension rings are closely related not only to Gorenstein homological properties of modules over the underlying rings but also to structure maps induced by extensions. However, existing characterizations often depend on the specific ring construction and on homological assumptions on the rings or bimodules involved. Therefore, it is natural to seek a unified categorical framework that provides a common perspective for understanding and characterizing Gorenstein homological properties over these different classes of rings.

Cleft extensions and cleft coextensions of abelian categories were introduced and systematically studied by Beligiannis in \cite{AB-2000}, providing a unified framework for the categorical study of various algebraic structures in ring theory. In particular, this framework encompasses several classical categorical constructions, such as module categories over extension rings, comma categories, and extension categories of abelian categories. Beligiannis also showed that every cleft extension of module categories is, up to isomorphism, induced by a $\theta$-extension of rings. This result provides a theoretical foundation for studying ring-theoretic constructions such as trivial extension rings and tensor rings within a unified categorical framework. On this basis, Kostas and Psaroudakis further employed cleft extension theory to investigate homological properties of rings in \cite{PKCP-2025}. In recent years, this framework has been applied to several research directions, including finitistic dimension theory, cotorsion pairs, extension dimensions and Rouquier dimensions, as well as Gorenstein flat-cotorsion dimensions and relative singularity categories (see \cite{KE-2025}, \cite{DDH-2026}, \cite{YJM-2024}, \cite{LL-2025} for details).

Kostas investigated the Gorenstein homological properties of cleft extensions and cleft coextensions of abelian categories in \cite{PK-2026}. Under suitable conditions involving the perfectness or coperfectness and nilpotency of the associated endofunctors, he established preservation results for Gorenstein projective and Gorenstein injective objects, respectively. Subsequently, motivated by compatible bimodules, Qin introduced the notion of compatible cleft extensions of abelian categories in \cite{YYQ-2025} and studied the preservation of Gorenstein projective objects by the associated functors. Moreover, Qin obtained necessary conditions for an object to be Gorenstein projective in terms of Gorenstein projectivity in the underlying category and the exactness of an associated complex. These conditions are also sufficient when the corresponding natural transformation is zero.

In view of the results of Kostas and Qin, it is natural to investigate the preservation and characterization of Gorenstein injective objects in the setting of cleft coextensions of abelian categories. In this paper, we pursue this line of research and explore applications of our results to several classes of rings. More specifically, we address the following three questions, which form the core of the present paper.

Question 1: For a cleft coextension $(\mathcal{B},\mathcal{A},i,e,r)$, under what conditions do the right adjoints $p$ and $r$ of $i$ and $e$, respectively, preserve Gorenstein injective objects?

Question 2: Can a unified criterion for the preservation properties in Question 1 be established for cleft coextensions?

Question 3: Given an object $X\in\mathcal{A}$ such that $p(X)$ is Gorenstein injective, under what additional conditions is $X$ Gorenstein injective?

In Section 2, we recall some basic notions and facts concerning Gorenstein injective objects and cleft coextensions of abelian categories.

In Section 3, we review several concrete examples of cleft coextensions, including $\zeta$-coextension categories, comma categories, module categories over Morita rings with zero bimodule homomorphisms, and module categories over polynomial rings. We also describe the associated functors explicitly and clarify the connections among these examples.

In Section 4, we first answer Question 1 by providing sufficient conditions under which the right adjoints $r$ and $p$ of $e$ and $i$, respectively, preserve Gorenstein injective objects (see Propositions 4.1, 4.2, and 4.3). To answer Question 2, we introduce the notion of a cocompatible cleft coextension (see Definition 4.4), which provides a unified framework for studying these preservation properties. For a cocompatible cleft coextension, both $r$ and $p$ preserve Gorenstein injective objects, and $r$ also reflects Gorenstein injectivity (see Remark 4.5). In particular, we establish sufficient conditions on a bimodule under which the cleft coextension induced by the corresponding formal triangular matrix ring is cocompatible (see Proposition 4.6). Furthermore, we provide three concrete examples of cocompatible cleft coextensions (see Examples 4.7, 4.8, and 4.9).

In Section 5, we further investigate the cocompatibility of cleft coextensions and prove that the cleft coextension $(\mathcal{B},\mathcal{A},i,e,r)$ is cocompatible whenever the endofunctor $\mathrm{F}$ is coperfect and nilpotent (see Proposition 5.1). Moreover, using the cleft coextension induced by a polynomial ring, we show that the nilpotency of $\mathrm{F}$ is not necessary for a cleft coextension to be cocompatible (see Example 5.4).

In Section 6, we address Question 3 by establishing a criterion for Gorenstein injectivity in $\mathcal{A}$. For a cocompatible cleft coextension $(\mathcal{B},\mathcal{A},i,e,r)$ and $X\in\mathcal{A}$, we construct a canonical complex
$e(X)\xrightarrow{\alpha_X}\mathrm{F}(e(X))
\xrightarrow{\beta_X}\mathrm{F}^2(e(X))$.
We prove that if $X$ is Gorenstein injective, then $p(X)$ is Gorenstein injective and the above complex is exact at $\mathrm{F}(e(X))$. Moreover, when the associated natural transformation $\zeta:\mathrm{F}\rightarrow \mathrm{F}^2$ is zero, these two conditions are also sufficient (see Theorem 6.2).

Finally, in Section 7, we apply Theorem 6.2 to the study of Gorenstein injective modules over $\theta$-extension rings, matrix rings, and polynomial rings. Under suitable hypotheses, we obtain characterizations of Gorenstein injective modules over trivial extension rings, Morita rings with zero bimodule homomorphisms, and formal triangular matrix rings (see Corollaries 7.3, 7.5, and 7.6). We also establish necessary conditions for an $R[x]$-module to be Gorenstein injective (see Corollary 7.10). Furthermore, Example 7.12 shows that the implication $(iii)\Rightarrow(i)$ in Corollary 7.10 (2) fails for every ring $R$. This example also shows that the assumption $\zeta=0$ cannot, in general, be omitted from the implication $(3)\Rightarrow(1)$ in Theorem 6.2.

\section{Preliminaries}
We recall some notions and basic facts for later use.

\vskip.2cm
{\bf 2.1. Gorenstein injective objects}

Let $\mathcal{A}$ be an abelian category.
Recall that a \emph{cochain complex} $(X,d)$ is a sequence of objects in $\mathcal{A}$
\[
(X,d) \colon \quad \cdots \xrightarrow{d^{-2}} X^{-1} \xrightarrow{d^{-1}} X^{0} \xrightarrow{d^{0}} X^{1} \xrightarrow{d^{1}} X^{2} \xrightarrow{d^{2}} \cdots
\]
with $d^{k+1}d^{k}=0$ for any $k\in\mathbb Z$. We call $X^{k}$ the \emph{$k$-th component} and $d^{k}$ the \emph{$k$-th differential}. For convenience, we write $X$ instead of $(X,d)$ and call $X$ a \emph{complex} when no confusion arises.
A complex $J\colon \quad \cdots \xrightarrow{d^{-2}} J^{-1} \xrightarrow{d^{-1}} J^{0} \xrightarrow{d^{0}} J^{1} \xrightarrow{d^{1}} J^{2} \xrightarrow{d^{2}} \cdots$ is called a \emph{complete $\mathcal{A}$-injective resolution} if $J$ is an exact complex of injective objects in $\mathcal{A}$, and $\operatorname{Hom}_{\mathcal{A}}(I,J)$ is exact for any injective object $I$.

\begin{df}\label{prop:2.4}{\rm{An object $K\in\mathcal{A}$ is called \emph{Gorenstein injective} (see \cite{EEE-1995}) if there exists a complete $\mathcal{A}$-injective resolution $J$ such that $K\cong\mathrm{Im}d^{0}$.
}}
\end{df}

\vskip.2cm
{\bf 2.2. Cleft coextensions of abelian categories}

We now recall the definition of a cleft coextension of abelian categories.

\begin{df}\label{prop:2.4}{\rm{
A \emph{cleft coextension of an abelian category $\mathcal{B}$} (see \cite{AB-2000}) is an abelian category $\mathcal{A}$ together with functors
\[
\xymatrix{
\mathcal{B} \ar[r]^{i} & \mathcal{A} \ar[r]^{e} & \mathcal{B} \ar@/^1.5pc/[l]^{r}
}
\]
satisfying the following:

(1) $e$ is a faithful exact functor.

(2) $(e,r)$ is an adjoint pair.

(3) There exists a natural isomorphism $ei \cong \operatorname{Id}_{\mathcal{B}}$.

We denote the above cleft coextension of $\mathcal{B}$ by $(\mathcal{B},\mathcal{A},i,e,r)$.
}}
\end{df}

The following properties of cleft coextensions are obtained from \cite{PK-2026}.

\begin{lem}\label{prop:2.4}{\it{
Let $(\mathcal{B},\mathcal{A},i,e,r)$ be a cleft coextension of the abelian category $\mathcal{B}$. Then the following statements hold:

$(1)$ $i$ is fully faithful and exact.

$(2)$ There exists a functor $p:\mathcal{A}\to\mathcal{B}$ such that $(i,p)$ is an adjoint pair.

$(3)$ There is a natural isomorphism $pr \cong \operatorname{Id}_{\mathcal{B}}$.

$(4)$ There exist left exact endofunctors $\mathrm{G}:\mathcal{A}\to\mathcal{A}$ of $\mathcal{A}$ and $\mathrm{F}:\mathcal{B}\to\mathcal{B}$ of $\mathcal{B}$ such that there is a short exact sequence
\[
0 \to \operatorname{Id}_{\mathcal{A}} \xrightarrow{} re \xrightarrow{} \mathrm{G} \to 0. \tag{2.1}
\]
Moreover, setting $\mathrm{F}=e\mathrm{G}i$, there is a split short exact sequence
\[
0 \to \operatorname{Id}_{\mathcal{B}} \xrightarrow{} er \xrightarrow{} \mathrm{F} \to 0. \tag{2.2}
\]

$(5)$ For any $n \ge 1$, we have $e \mathrm{G}^n \cong \mathrm{F}^n e$, and hence the functor $\mathrm{G}$ is nilpotent if and only if the functor $\mathrm{F}$ is nilpotent. For any $A \in \mathcal{A}$ and any $n \ge 1$, there is an exact sequence
\[
0 \to \mathrm{G}^{n}(A) \xrightarrow{} r \mathrm{F}^{n} e(A) \xrightarrow{} \mathrm{G}^{n+1}(A) \to 0. \tag{2.3}
\]
}}
\end{lem}

From now on, we assume that $\mathcal{A}$ and $\mathcal{B}$ are abelian categories with enough projective and injective objects, $(\mathcal{B},\mathcal{A},i,e,r)$ is a cleft coextension of $\mathcal{B}$, and all subcategories of $\mathcal{A}$ and $\mathcal{B}$ are full subcategories and closed under isomorphisms. All rings considered in this paper are nonzero associative rings with identity, and all modules are unitary. For any ring $R$, we denote by $R$-Mod the category of left $R$-modules.
For a left (right) $R$-module $X$, we denote its character right (left) $R$-module by $X^+=\operatorname{Hom}_\mathbb{Z}(X,\mathbb{Q}/\mathbb{Z})$. We use $\operatorname{Add}X$ and $\operatorname{Prod}X$ to denote the classes of direct summands of arbitrary direct sums and direct products of copies of $X$, respectively.
We denote by $\mathcal{I}(\mathcal{A})$ and $\mathcal{GI}(\mathcal{A})$ the classes of all injective and Gorenstein injective objects in $\mathcal{A}$, respectively. Similarly, for any ring $R$, we write $\mathcal{I}(R)$ and $\mathcal{GI}(R)$ for the corresponding classes in $R$-Mod.
For an object $Y\in\mathcal{A}$, we write $\operatorname{pd}_\mathcal{A}Y$ and $\operatorname{id}_\mathcal{A}Y$ for the projective and injective dimensions of $Y$, respectively.

\vskip.2cm
{\bf 2.3. Right derived functors and nilpotent functors}

Let $\mathrm{T}:\mathcal{A}\to\mathcal{B}$ be a left exact covariant functor.
Fix an object $X\in\mathcal{A}$ and an integer $n\geq 1$. Take an injective resolution of $X$
$$0\to X\to I^0\xrightarrow{d^0} I^1\xrightarrow{d^1}I^2\xrightarrow{d^2}\cdots$$
and denote its deleted complex by $\Gamma$.
Applying $\mathrm{T}$ to $\Gamma$, we obtain a complex
$$\mathrm{T}(\Gamma) :0\xrightarrow{}\mathrm{T}(I^0) \xrightarrow{\mathrm{T}(d^0)} \mathrm{T}(I^1) \xrightarrow{\mathrm{T}(d^1)} \mathrm{T}(I^2) \xrightarrow{\mathrm{T}(d^2)} \cdots.$$
The $n$-th cohomology object of $\mathrm{T}(\Gamma)$ is given by
$\mathrm{H}^n(\mathrm{T}(\Gamma))=
\mathrm{Ker}\mathrm{T}(d^n)/\mathrm{Im}\mathrm{T}(d^{n-1})$.
Set $\mathbb{R}^n\mathrm{T}(X)=\mathrm{H}^n(\mathrm{T}(\Gamma))$. Then $\mathbb{R}^n\mathrm{T}$ is called the \emph{$n$-th right derived functor of $\mathrm{T}$}.

Recall that an object $X\in\mathcal{A}$ is called \emph{$\mathrm{T}$-acyclic} if $\mathbb{R}^{k}
\mathrm{T}(X)=0$ for all $k\geqslant1$. A \emph{$\mathrm{T}$-acyclic resolution} of $X$ is an exact sequence
$0\rightarrow X\rightarrow L^{0}\rightarrow L^{1}\rightarrow L^{2}\rightarrow L^{3}\rightarrow\cdots$
such that each $L^{k}$ is $\mathrm{T}$-acyclic. By \cite[2.5.1]{CA-1994}, the right derived functors of $\mathrm{T}$ can be computed via any $\mathrm{T}$-acyclic resolution.

Further, assume that $\mathrm{T}:\mathcal{A}\to\mathcal{A}$ is a left exact endofunctor. We denote by $\mathrm{T}^n$ the $n$-fold composition of the functor $\mathrm{T}$ with itself. Namely, $
\mathrm{T}^n := \underbrace{\mathrm{T}\mathrm{T}\cdots\mathrm{T}}_{n \text{ factors}}
$.
By convention, we set $\mathrm{T}^0=\mathrm{Id}_{\mathcal{A}}$. The functor $\mathrm{T}$ is called \emph{nilpotent} if there exists a positive integer $k$ such that $\mathrm{T}^k=0$.
We now assume that $\mathrm{T}$ satisfies $\mathbb{R}^{j}\mathrm{T}^{k}(\mathrm{T}(I))=0$ for every $I\in\mathcal{I}(\mathcal{A})$ and all integers $j,~k\geqslant1$.
The functor $\mathrm{T}$ is called \textit{coperfect} (see \cite[Definition 3.8]{PK-2026}) if the following conditions are satisfied:

(1) There exists an integer $n \geq 0$ such that for all integers $j,~k\geq 1$ with $j+k \geq n+1$, we have $\mathbb{R}^j\mathrm{T}^k= 0$.

(2) For any $I \in \operatorname{\mathcal{I}}(\mathcal{A})$, we have $\operatorname{id}_{\mathcal{A}}\mathrm{T}(I)< \infty$.

\noindent An object $Y\in\mathcal{A}$ is called \emph{$\mathrm{T}$-injective} (see \cite[Lemma 3.10 and Definition 3.11]{PK-2026}) if $\mathbb R^j\mathrm{T}(\mathrm{T}^k(Y))=0$ for all integers $j\geq 1$ and $k\geq 0$, or equivalently, $\mathbb R^j\mathrm{T}^s(\mathrm{T}^k(Y))=0$ for all integers $j,~s\geq 1$ and $k\geq 0$, or equivalently, $\mathbb R^j\mathrm{T}^k(Y)=0$ for all integers $j,~k\geq 1$.

\section{Examples of cleft coextensions of abelian categories}
Several familiar constructions in the theory of abelian categories give rise to cleft coextensions. In this section, we describe these constructions and their associated functors explicitly. We begin with $\zeta$-coextensions and comma categories, and then consider module categories over Morita rings with zero bimodule homomorphisms and over polynomial rings. The following diagram illustrates the relationships among these constructions, where the inclusions are understood up to equivalence or isomorphism of categories. Several of these examples will be used in subsequent sections to study Gorenstein injective objects.
$$
\begin{array}{ccccc}
\left\{\makecell[c]{$module~category~over~a$\\$formal~triangular~matrix~ring$}\right\} & \subseteq & \left\{\makecell[c]{ $module~category~over~a$\\$Morita ring with zero$\\$bimodule homomorphisms$}\right\} & & \\[6pt]
& & \vcenter{\hbox{\rotatebox{-90}{$\subseteq$}}} & & \\[6pt]
\vcenter{\hbox{\rotatebox{-90}{$\subseteq$}}} & & \left\{\makecell[c]{$module~category~over~a$\\ $trivial extension ring$}\right\} & & \\[6pt]
& & \vcenter{\hbox{\rotatebox{-90}{$\subseteq$}}} & & \\[6pt]
\left\{\makecell[c]{$comma~category$}\right\} & \subseteq & \left\{\makecell[c]{$left~trivial~extension~category$\\ $of~an~abelian~category$}\right\} & & \\[6pt]
& & \vcenter{\hbox{\rotatebox{-90}{$\subseteq$}}} & & \\[6pt]
\left\{\makecell[c]{$module~category~over$\\ $a~polynomial~ring$}\right\} & \subseteq & \{\makecell[c]{\zeta$-coextension~of~an~abelian~category$}\} & &
\end{array}
$$

\vskip.2cm
{\bf 3.1. $\zeta$-Coextensions of abelian categories}

We first recall the definition of a \emph{$\zeta$-coextension of $\mathcal{B}$} (see \cite{NM-1993}). Let $\mathrm{T}:\mathcal B\to\mathcal B$ be a covariant, additive, left exact functor and
$\zeta: \mathrm{T}\to\mathrm{T}^2$ be a natural transformation. Assume that $\zeta$ is \emph{coassociative}, that is, $\mathrm{T}(\zeta_X)\circ\zeta_X=\zeta_{\mathrm{T}(X)}\circ\zeta_X$ for any $X\in\mathcal B$, which means that the following diagram commutes
\[
\xymatrix{
\mathrm{T}(X)\ar[r]^{\zeta_{X}}\ar[d]_{\zeta_{X}} & \mathrm{T}^{2}(X)\ar[d]^{\mathrm{T}(\zeta_{X})}\\
\mathrm{T}^{2}(X)\ar[r]^{\zeta_{\mathrm{T}(X)}}& \mathrm{T}^{3}(X).
}
\]
We denote by $\mathrm{T}\rtimes_\zeta \mathcal{B}$ the category defined as follows, which is called a $\zeta$-coextension of $\mathcal{B}$. The objects are pairs $(X,f)$, where $X\in\mathcal B$ and $f\in\mathrm{Hom}_{\mathcal B}(X,\mathrm{T}(X))$ such that $\mathrm{T}(f)\circ f=\zeta_{X}\circ f$. A morphism $\alpha\colon(X,f)\rightarrow(Y,g)$ in $\mathrm{T}\rtimes_\zeta\mathcal{B}$ is a morphism $\alpha\in\mathrm{Hom}_{\mathcal{B}}(X,Y)$ in $\mathcal{B}$ satisfying $\mathrm{T}(\alpha)\circ f = g\circ\alpha$. By \cite[Proposition 1.2]{NM-1993}, $\mathrm{T}\rtimes_\zeta\mathcal{B}$ is an abelian category. Moreover, a sequence of the form
$$
0\xrightarrow{}(X,f)\xrightarrow{\alpha}(Y,g)\xrightarrow{\beta}(Z,h)\xrightarrow{}0
$$
is exact if and only if the sequence
$$
0\xrightarrow{} X\xrightarrow{\alpha} Y\xrightarrow{\beta} Z\xrightarrow{}0
$$
is exact.

By \cite[Section 2.4]{AB-2000-2}, there exists a cleft coextension of $\mathcal{B}$
$$
\xymatrix{
\mathcal{B} \ar[r]^{i' \quad}& \mathrm{T}\rtimes_\zeta\mathcal{B}\ar@/^1.5pc/[l]^{p'}\ar[r]^{\quad e'}& \mathcal{B},\ar@/^1.5pc/[l]^{r'}\ar@(ur,ul)_{\mathrm{T}}
}
$$
where the functors are given as follows:

$(1)$ The functor $i'$ is defined by $i'(X)=(X,0)$ for any object $X\in\mathcal{B}$, and $i'(\alpha)=\alpha$ for any morphism $\alpha:X\rightarrow X'$ in $\mathcal{B}$.

$(2)$ The functor $e'$ is defined by $e'(X,f)=X$ for any object $(X,f)\in\mathrm{T}\rtimes_{\zeta} \mathcal{B}$, and $e'(\alpha)=\alpha$ for any morphism $\alpha:(X,f)\rightarrow(X',f')$ in $\mathrm{T}
\rtimes_{\zeta}\mathcal{B}$.

$(3)$ The functor $r'$ is defined by $r'(X)=(X \oplus \mathrm{T}(X),\left(\begin{smallmatrix}0 & 1_{\mathrm{T}(X)} \\ 0& \zeta_X \end{smallmatrix}\right))$ for any object $X\in\mathcal{B}$, and $r'(\alpha)=
\left(\begin{smallmatrix}\alpha & 0\\0 & \mathrm{T}(\alpha)\end{smallmatrix}\right)$ for any morphism $\alpha:X\rightarrow X'$ in $\mathcal{B}$.

$(4)$ The functor $p'$ is defined by $p'(X,f)=\mathrm{Ker}f$ for any object $(X,f)\in\mathrm{T} \rtimes_\zeta \mathcal{B}$, and $p'(\alpha)=\alpha^{'}$ for any morphism $\alpha:(X,f)\rightarrow
(X',f')$, where $\alpha'$ satisfies the following commutative diagram
$$
\xymatrix@C=4em{
0\ar[r]^{}&\mathrm{Ker}f \ar[r]^{} \ar@{-->}[d]^{\alpha'} & X \ar[r]^{f} \ar[d]^{\alpha} & \mathrm{T}(X) \ar[d]^{\mathrm{T}(\alpha)}\\
0\ar[r]^{}&\mathrm{Ker}f'\ar[r]^{} & X' \ar[r]^{f'} & \mathrm{T}(X').
}
$$

The functors $i'$ and $e'$ are exact, $e'$ is faithful, and $(i',p')$ and $(e',r')$ are adjoint pairs. Moreover, $e'i'\cong\operatorname{Id}_{\mathcal {B}}$ and $p'r'\cong\mathrm{Id}_{\mathcal B}$.

\begin{rem}\label{prop:2.4}{\rm{(1) In particular, if $\zeta=0$, then $\mathrm{T}\rtimes\mathcal{B}:=
\mathrm{T}\rtimes_0\mathcal{B}$ is the left trivial extension of $\mathcal{B}$ by the functor $\mathrm{T}$ (see \cite[Section 1]{RM-1975}). In this case, there exists a cleft coextension $(\mathcal{B},\mathrm{T}\rtimes\mathcal{B},i',e',r')$.

(2) Let $R$ be a ring and $M$ an $R$-$R$-bimodule. We define the \emph{trivial extension} of $R$ by $M$ (see \cite{RM-1975}) to be the ring whose additive group is $R\oplus M$ with multiplication given by $(r,m)\cdot(r',m')=(rr',mr'+rm')$. We denote this ring by $R\ltimes M$. If $\mathcal{B}$ is the category of left $R$-modules and $\mathrm{T}=\mathrm{Hom}_{R}(M,-)$, then it follows from \cite[Section 1]{RM-1975} that $\mathrm{Hom}_{R}(M,-)\rtimes R\text{-}\mathrm{Mod}$ is isomorphic to $R\ltimes M\text{-}\mathrm{Mod}$.
Now, we will identify $R\ltimes M\text{-}\mathrm{Mod}$ with $\mathrm{Hom}_{R}(M,-)\rtimes R\text{-}\mathrm{Mod}$.
Then there is a cleft coextension of $R\text{-}\mathrm{Mod}$
$$
\xymatrix{
R\text{-}\mathrm{Mod} \ar[r]^{i' \quad}& R\ltimes M\text{-}\mathrm{Mod}\ar@/^1.5pc/[l]^{p'}\ar[r]^{\quad e'}& R\text{-}\mathrm{Mod}.\ar@/^1.5pc/[l]^{r'}\ar@(ur,ul)_{\mathrm{Hom}_{R}(M,-)}
}
$$
}}
\end{rem}

\vskip.2cm
{\bf 3.2. Comma categories}

Let $\mathrm{T}:\mathcal{A}\rightarrow\mathcal{B}$ be an additive covariant functor. We recall from \cite{NM-1983} the \emph{comma category} $(\mathcal{B}\downarrow \mathrm{T})$. The objects are triples $\left(\begin{smallmatrix}A\\B\end{smallmatrix}\right)_{\varphi}$ with $A\in\mathcal{A}$, $B\in\mathcal{B}$ and $\varphi:B\rightarrow\mathrm{T}(A)$ a morphism in $\mathcal{B}$. A morphism $\left(\begin{smallmatrix}a\\b\end{smallmatrix}\right):\left(\begin{smallmatrix}A\\B
\end{smallmatrix}\right)_{\varphi}\rightarrow\left(\begin{smallmatrix}
A'\\B'\end{smallmatrix}\right)_{\varphi^{'}}$ is given by two morphisms $a:A\rightarrow A'$ in $\mathcal{A}$ and $b:B\rightarrow B'$ in $\mathcal{B}$ such that $\varphi^{'}b=\mathrm{T}(a)\varphi$. Now, assume that $\mathrm{T}$ is left exact. By \cite[Proposition 1.1]{NM-1983}, $(\mathcal{B}\downarrow\mathrm{T})$ is an abelian category. By \cite[Section 1]{RM-1975} and Remark 3.1 (1), there exists a cleft coextension of $\mathcal{B}\times\mathcal{A}$
$$
\xymatrix{
\mathcal{B}\times \mathcal{A} \ar[r]^{i~~} & (\mathcal{B}\downarrow \mathrm{T}) \ar@/^1.5pc/[l]^{p}\ar[r]^{e} & \mathcal{B}\times\mathcal{A},\ar@/^1.5pc/[l]^{r}\ar@(ur,ul)_{\mathrm{F}}
}
$$
where the functors are given as follows:

$(1)$ The functor $i$ is defined by $i(B,A)=\left(\begin{smallmatrix}A\\B\end{smallmatrix}\right)_{0}$ for any object $(B,A)\in\mathcal{B}\times\mathcal{A}$, and $i(b,a)=\left(\begin{smallmatrix}a\\b
\end{smallmatrix}\right)$ for any morphism $(b,a):(B,A)\rightarrow(B',A')$ in $\mathcal{B}\times
\mathcal{A}$.

$(2)$ The functor $e$ is defined by $e\left(\begin{smallmatrix}A\\B\end{smallmatrix}
\right)_{\varphi}=(B,A)$ for any object $\left(\begin{smallmatrix}A\\B\end{smallmatrix}
\right)_{\varphi}\in(\mathcal{B}\downarrow\mathrm{T})$, and $e\left(\begin{smallmatrix}a\\b
\end{smallmatrix}\right)=(b,a)$ for any morphism $\left(\begin{smallmatrix}a\\b\end{smallmatrix}\right)
:\left(\begin{smallmatrix}A\\B\end{smallmatrix}\right)_{\varphi}\rightarrow\left(\begin{smallmatrix}
A'\\B'\end{smallmatrix}\right)_{\varphi^{'}}$ in $(\mathcal{B}\downarrow\mathrm{T})$.

$(3)$ The functor $r$ is defined by $r(B,A)=\left(\begin{smallmatrix}A\\B\oplus \mathrm{T}(A)\end{smallmatrix}\right)_{(0,1_{\mathrm{T}(A)})}$ for any object $(B,A)\in\mathcal{B}\times\mathcal{A}$, and $r(b,a)=\left(\begin{smallmatrix}a\\b\oplus \mathrm{T}(a)\end{smallmatrix}\right)$ for any morphism $(b,a):(B,A)\rightarrow(B',A')$ in $\mathcal{B}\times\mathcal{A}$.

$(4)$ The functor $p$ is defined by $p\left(\begin{smallmatrix}A\\B\end{smallmatrix}
\right)_{\varphi}=(\mathrm{Ker}\varphi,A)$ for any object $\left(\begin{smallmatrix}A\\B
\end{smallmatrix}\right)_{\varphi}\in(\mathcal{B}\downarrow\mathrm{T})$, and for any morphism $\left(\begin{smallmatrix}a\\b\end{smallmatrix}\right):\left(\begin{smallmatrix}A\\B\end{smallmatrix}
\right)_{\varphi}\rightarrow\left(\begin{smallmatrix}A'\\B'\end{smallmatrix}\right)_{\varphi^{'}}$ in $(\mathcal{B}\downarrow\mathrm{T})$, $p\left(\begin{smallmatrix}a\\b\end{smallmatrix}\right)=(b',a)$, where $b'$ satisfies the following commutative diagram
$$
\xymatrix@C=3em{
0\ar[r]^{}& \mathrm{Ker}\varphi \ar[r]^{} \ar@{-->}[d]_{b'} & B \ar[r]^{\varphi~~~} \ar[d]_{b} & \mathrm{T}(A) \ar[d]^{T(a)} \\
0\ar[r]^{}& \mathrm{Ker}\varphi^{'} \ar[r]^{} & B' \ar[r]^{\varphi^{'}~~} & \mathrm{T}(A').
}
$$

$(5)$ The functor $\mathrm{F}$ is defined by $\mathrm{F}(B,A)=(\mathrm{T}(A),0)$ for any object $(B,A)\in\mathcal{B}\times\mathcal{A}$, and $\mathrm{F}(b,a)=(\mathrm{T}(a),0)$ for any morphism $(b,a):(B,A)\rightarrow(B',A')$ in $\mathcal{B}\times\mathcal{A}$.

Note that $\mathrm{F}^2=0$. Hence, the comma category $(\mathcal{B}\downarrow\mathrm{T})$ is isomorphic to the left trivial extension category $\mathrm{F}\rtimes(\mathcal{B}\times\mathcal{A})$ via the correspondence
$\left(\begin{smallmatrix}A\\B\end{smallmatrix}
\right)_{\varphi}\mapsto ((B,A),(\varphi,0))$
on objects and $ \binom{a}{b}\mapsto(b,a)$
on morphisms.

\vskip.2cm
{\bf 3.3. Morita rings with zero bimodule homomorphisms}

Next, we consider \emph{Morita rings with zero bimodule homomorphisms}. Let $A,~B$ be rings, $M$ a $B$-$A$-bimodule, and $N$ an $A$-$B$-bimodule. Define the Morita ring with zero bimodule homomorphisms by $\Lambda_{(0,0)}:=\left(\begin{smallmatrix} A & {}_A N_B \\ {}_B M_A & B \end{smallmatrix}\right)$.

It follows from \cite[Theorem 1.5]{ELG-1982} and the tensor-Hom adjunctions that $\Lambda_{(0,0)}$-$\mathrm{Mod}$ is equivalent to the category $\Psi$, whose objects are tuples $(X,Y,f,g)$ with $X\in A\text{-Mod}$, $Y \in B\text{-Mod}$, $f\in \mathrm{Hom}_A(X,\mathrm{Hom}_B(M,Y))$, $g\in\mathrm{Hom}_B(Y,\mathrm{Hom}_A(N,X))$, satisfying
the relations $\mathrm{Hom}_{B}(M,g)f=0,\quad\mathrm{Hom}_{A}(N,f)g=0$. Let $(X,Y,f,g)$, $(X',Y',f',g')\in\Psi$. A morphism $(X,Y,f,g)\to(X',Y',f',g')$ is a pair $(\alpha,\beta)$, where $\alpha:X \to X'$ is a left $A$-morphism and $\beta:Y \to Y'$ is a left $B$-morphism, satisfying the following commutative diagrams
$$
\xymatrix{
X \ar[r]^{\alpha} \ar[d]_{f}
& X' \ar[d]^{f'} \\
\operatorname{Hom}_B(M,Y)
\ar[r]^{\operatorname{Hom}_B(M,\beta)}
& \operatorname{Hom}_B(M,Y'),
}
\qquad
\xymatrix{
Y \ar[r]^{\beta} \ar[d]_{g}
& Y' \ar[d]^{g'} \\
\operatorname{Hom}_A(N,X)
\ar[r]^{\operatorname{Hom}_A(N,\alpha)}
& \operatorname{Hom}_A(N,X').
}
$$
Now, we will identify $\Lambda_{(0,0)}$-$\mathrm{Mod}$ with $\Psi$.
By \cite{RM-1975}, there exists a ring isomorphism
$$\theta:\Lambda_{(0,0)}\rightarrow
(A\times B)\ltimes (M\oplus N)$$
given by $\left(\begin{smallmatrix}a & n \\m & b\end{smallmatrix}\right)\mapsto ((a,b),(m,n))$ for any $a\in A$, $b\in B$, $m\in M$ and $n\in N$. Here, $M\oplus N$ is viewed as an $(A\times B)$-$(A\times B)$-bimodule via
$(a,b)(m,n)(a',b')=(bma',anb')$
for all $a$, $a'\in A$, $b$, $b'\in B$, $m\in M$, and $n\in N$.
Thus, $\Lambda_{(0,0)}$ is a trivial extension of $A\times B$ by $M\oplus N$.
Under the canonical identification of $(A\times B)$-Mod with $A$-Mod $\times\,B$-Mod, the ring isomorphism $\theta$ induces an isomorphism of categories
$$\Theta:\Lambda_{(0,0)}\text{-Mod}\rightarrow(A\times B)\ltimes (M\oplus N)\text{-Mod}$$ given by $(X,Y,f,g)\mapsto((X,Y),(f,g))$ for any $(X,Y,f,g)\in\Lambda_{(0,0)}
\text{-Mod}$ and by $(\alpha,\beta)\mapsto(\alpha,\beta)$ for any morphism $(\alpha,\beta):(X,Y,f,g)
\rightarrow(X',Y',f',g')$ in $\Lambda_{(0,0)}\text{-}\mathrm{Mod}$. By Remark 3.1 (2), there exists a cleft coextension of $(A\times B)\text{-}\mathrm{Mod}$
$$
\xymatrix{
(A\times B)\text{-}\mathrm{Mod}
\ar[r]^{~~i}
& \Lambda_{(0,0)}\text{-}\mathrm{Mod}
\ar@/^1.5pc/[l]^{p}
\ar[r]^{e \quad}
& (A\times B)\text{-}\mathrm{Mod},
\ar@/^1.5pc/[l]^{r}
\ar@(ur,ul)_{\mathrm{F}}
}
$$
where the functors are given as follows:

$(1)$ The functor $i$ is defined by $i(X,Y)=(X,Y,0,0)$ for any $(X,Y)\in(A\times B)\text{-}\mathrm{Mod}$, and $i(a,b)=(a,b)$ for any morphism $(a,b):(X,Y)\rightarrow
(X',Y')$ in $(A\times B)\text{-}\mathrm{Mod}$.

$(2)$ The functor $e$ is defined by $e(X,Y,f,g)=(X,Y)$ for any $(X,Y,f,g)\in\Lambda_{(0,0)}
\text{-}\mathrm{Mod}$, and $e(a,b)=(a,b)$ for any morphism $(a,b):(X,Y,f,g)
\rightarrow(X',Y',f',g')$ in $\Lambda_{(0,0)}\text{-}\mathrm{Mod}$.

$(3)$ The functor $r$ is defined by $r(X,Y)=\left(X\oplus\mathrm{Hom}_B(M,Y),Y\oplus\mathrm{Hom}_A(N,X),
f_r,g_r\right)$ for any $(X,Y)\in(A\times B)\text{-}\mathrm{Mod}$, where $f_r=
\left(\begin{smallmatrix}
0&1\\
0&0
\end{smallmatrix}\right),
g_r=
\left(\begin{smallmatrix}
0&1\\
0&0
\end{smallmatrix}\right)$, and $$r(a,b)=\left(a\oplus\mathrm{Hom}_B(M,b),b\oplus
\mathrm{Hom}_A(N,a)\right)$$
for any morphism $(a,b):(X,Y)\rightarrow
(X',Y')$ in $(A\times B)\text{-}\mathrm{Mod}$.

$(4)$ The functor $p$ is defined by $p(X,Y,f,g)=(\operatorname{Ker}f,\operatorname{Ker}g)$ for any $(X,Y,f,g)\in\Lambda_{(0,0)}\text{-}\mathrm{Mod}$, and $p(a,b)=(a',b')$ for any morphism $(a,b):(X,Y,f,g)\longrightarrow(X',Y',f',g')$ in $\Lambda_{(0,0)}\text{-}\mathrm{Mod}$, where $a'$ and $b'$ satisfy the following commutative diagrams
$$
\xymatrix{
0\ar[r]^{}&\operatorname{Ker}f \ar[r]^{}\ar@{-->}[d]_{a'}& X\ar[r]^{f~~~\quad\quad}\ar[d]^a& \operatorname{Hom}_B(M,Y)\ar[d]^{\operatorname{Hom}_B(M,b)}\\
0\ar[r]^{}&\operatorname{Ker}f'\ar[r]^{}& X'\ar[r]^{f'~~~\quad\quad}& \operatorname{Hom}_B(M,Y')
}
$$
and
$$
\xymatrix{
0\ar[r]^{}&\operatorname{Ker}g\ar[r]^{}\ar@{-->}[d]_{b'}& Y\ar[r]^{g~~~\quad\quad}\ar[d]^b& \operatorname{Hom}_A(N,X)\ar[d]^{\operatorname{Hom}_A(N,a)}\\
0\ar[r]^{}&\operatorname{Ker}g'\ar[r]^{}& Y'\ar[r]^{g'~~~\quad\quad}& \operatorname{Hom}_A(N,X').
}
$$

$(5)$ The functor $\mathrm{F}$ is defined by $\mathrm{F}(X,Y)=\left(\mathrm{Hom}_B(M,Y),\mathrm{Hom}
_A(N,X)\right)$ for any $(X,Y)\in(A\times B)\text{-}\mathrm{Mod}$, and $\mathrm{F}(a,b)=\left(\mathrm{Hom}_B(M,b),\mathrm{Hom}_A(N,a)\right)$ for any morphism $(a,b):(X,Y)\rightarrow(X',Y')$ in $(A\times B)\text{-}\mathrm{Mod}$.

\begin{rem}\label{prop:2.4}{\rm{When $N=0$, the Morita ring $\Lambda_{(0,0)}$ reduces to the formal triangular matrix ring $\Lambda=\left(\begin{smallmatrix} A & 0 \\ {}_B M_A & B \end{smallmatrix}\right)$. Then there is a cleft coextension of $(A\times B)\text{-}\mathrm{Mod}$
$$
\xymatrix{
(A\times B)\text{-}\mathrm{Mod}\ar[r]^{~~~\quad i}& \Lambda\text{-}\mathrm{Mod}\ar@/^1.5pc/[l]^{p}\ar[r]^{e~~~\quad}& (A\times B)\text{-}\mathrm{Mod},\ar@/^1.5pc/[l]^{r}\ar@(ur,ul)_{\mathrm{F}}
}
$$
where $i(X,Y)=(X,Y,0)$, $e(X,Y,f)=(X,Y)$, $r(X,Y)=(X\oplus\mathrm{Hom}_B(M,Y),Y,(0,1))$, $p(X,Y,f)=(
\mathrm{Ker}f,Y)$ and $\mathrm{F}(X,Y)=(\mathrm{Hom}_B(M,Y),0)$. In particular, $\mathrm{F}^2=0$. Moreover, this cleft coextension can also be obtained from Section 3.2 by taking $\mathrm{T}=\operatorname{Hom}_B(M,-)$.
}}
\end{rem}

\vskip.2cm
{\bf 3.4. Polynomial rings}

Let $R$ be a ring. By our standing assumptions, $R$ is a nonzero associative ring with identity. Throughout, $R[x]$ denotes the polynomial ring over $R$  in one central indeterminate $x$. It follows from \cite[Theorem 2.2]{LXM-2026} that $R[x]\text{-}\mathrm{Mod}$ is equivalent to the category $\Xi$, whose objects are pairs $(X,f)$ with $X \in R\text{-}\mathrm{Mod}$ and $f\in\mathrm{Hom}_R (X,X)$.
Let $(X,f)$, $(Y,g)\in\Xi$. A morphism $\alpha:(X,f)\rightarrow(Y,g)$ is a morphism $\alpha\in\mathrm{Hom}_R (X,Y)$ satisfying the following commutative diagram
\[
\xymatrix{
X \ar[r]^{\alpha} \ar[d]_{f} & Y \ar[d]^{g} \\
X \ar[r]^{\alpha} & Y,
}
\]
that is, $g \alpha=\alpha f$.
Now, we will identify $R[x]\text{-}\mathrm{Mod}$ with $\Xi$.
By observation and \cite[Theorem 2.1]{LXM-2026}, there exists a cleft coextension of $R\text{-Mod}$
$$
\xymatrix{
R\text{-Mod} \ar[r]^{i}& R[x]\text{-}\mathrm{Mod}\ar@/^1.5pc/[l]^{p}\ar[r]^{e}& R\text{-Mod},\ar@/^1.5pc/[l]^{r}\ar@(ur,ul)_{\mathrm{F}}
}
$$
where the functors are given as follows:

$(1)$ The functor $i$ is defined by $i(X)=(X,0)$ for any $X\in R\text{-}\mathrm{Mod}$, and $i(\alpha)=\alpha$ for any morphism $\alpha: X\to Y$ in $R\text{-}\mathrm{Mod}$.

$(2)$ The functor $e$ is defined by $e(X,f)=X$ for any $(X,f)\in R[x]\text{-}\mathrm{Mod}$, and $e(\alpha)=\alpha$ for any morphism $\alpha: (X,f)\to(Y,g)$ in $R[x]\text{-}\mathrm{Mod}$.

$(3)$ The functor $r$ is defined by $r(X)=(X^{\mathbb N},v)$ for any $X\in R\text{-}\mathrm{Mod}$, where $v(x_1,x_2,x_3,\ldots)=(x_2,x_3,x_4,\ldots)$, and $r(\alpha)=\alpha^{\mathbb N}$ for any morphism $\alpha\colon X\to Y$ in $R\text{-}\mathrm{Mod}$, where $\alpha^{\mathbb{N}}\colon X^{\mathbb{N}}\to Y^{\mathbb{N}}$ is the product of copies of $\alpha$.

$(4)$ The functor $p$ is defined by $p(X,f)=\ker f$ for any $(X,f)\in R[x]\text{-}\mathrm{Mod}$, and $p(\alpha)=\alpha'$ for any morphism $\alpha\colon(X,f)\to(Y,g)$ in $R[x]\text{-}\mathrm{Mod}$, where $\alpha'$ satisfies the following commutative diagram
$$
\xymatrix{
0\ar[r]^{}&\ker f\ar[r]^{}\ar@{-->}[d]_{\alpha'}
&X\ar[r]^{f}\ar[d]_{\alpha}
&X\ar[d]^{\alpha}\\
0\ar[r]^{}&\ker g\ar[r]^{}
&Y\ar[r]^{g}
&Y.
}
$$

$(5)$ The functor $\mathrm{F}$ is defined by $\mathrm{F}(X)=X^{\mathbb{N}-1}=X^{\mathbb{N}}/\{(x,0,0,\dots)\mid x \in X\}
$ for any $X\in R\text{-}\mathrm{Mod}$, and $\mathrm{F}(\alpha)=\alpha^{\mathbb{N}-1}$ for any morphism $\alpha\colon X\to Y$ in $R\text{-}\mathrm{Mod}$.

The functors $i$ and $e$ are exact, $e$ is faithful, and $(i,p)$ and $(e,r)$ are adjoint pairs. Moreover, $ei\cong\mathrm{Id}_{R\text{-}\mathrm{Mod}}$ and $pr\cong\mathrm{Id}_{R\text{-}\mathrm{Mod}}$. We will return to this cleft coextension in Example 5.4 and Section 7.2 to study the associated endofunctor $\mathrm{F}$ and Gorenstein injective modules over polynomial rings, respectively.

\section{Preservation of Gorenstein injective objects under cleft coextensions}

In this section, we investigate conditions under which the functors $p$ and $r$ preserve Gorenstein injective objects. We first establish sufficient conditions for these preservation properties. Motivated by these results, we then introduce the notion of cocompatible cleft coextensions and provide concrete examples in the setting of formal triangular matrix rings.

\vskip.2cm
{\bf 4.1. Preservation criteria for the functors $r$ and $p$}

For the cleft coextension $(\mathcal{B},\mathcal{A},i,e,r)$, since $i$ and $e$ are exact functors, their right adjoints $p$ and $r$ preserve injective objects.
This naturally raises the following question:

Question $1$: Under what conditions do the functors $p$ and $r$ also preserve Gorenstein injective objects?

\begin{prop}\label{prop:2.4}{\it{Assume that for any complete $\mathcal{B}$-injective resolution $J$ and any $I \in \mathcal{I}(\mathcal{B})$, both complexes $\mathrm{F}(J)$ and $\operatorname{Hom}_{\mathcal{B}}(\mathrm{F}(I),J)$ are exact. Then $r$ preserves Gorenstein injective objects.
}}
\end{prop}
\begin{proof} Let $X \in \mathcal{GI}(\mathcal{B})$. Then there exists a complete $\mathcal{B}$-injective resolution $J$ such that $X \cong \mathrm{Im}d^0$. Since $r$ preserves injective objects, $r(J)$ is a complex of injective objects in $\mathcal{A}$. It follows from the exact sequence (2.2) that there is a short exact sequence of complexes
\[
0 \to J \xrightarrow{} er(J) \xrightarrow{} \mathrm{F}(J) \to 0.
\]
By assumption, both $J$ and $\mathrm{F}(J)$ are exact, which implies that $er(J)$ is exact. Since $e$ is exact, for any $k\in \mathbb{Z}$, we have
$$
e(\mathrm{H}^k(r(J))) \cong \mathrm{H}^k(er(J)) = 0.
$$
Since $e$ is faithful, we have $\mathrm{H}^k(r(J)) = 0$. Therefore, $r(J)$ is exact. For any $L\in \mathcal{I}(\mathcal{A})$, since $(e,r)$ is an adjoint pair, we have
$$
\operatorname{Hom}_{\mathcal{B}}(e(L),J) \cong \operatorname{Hom}_{\mathcal{A}}(L,r(J)).
$$
By \cite[Lemma 2.6]{PK-2026}, $L$ is a direct summand of $r(E)$ for some $E \in \mathcal{I}(\mathcal{B})$. Next, we claim that $\operatorname{Hom}_{\mathcal{B}}(er(E),J)$ is exact. Applying the exact sequence (2.2), we obtain the following short exact sequence
\[
0 \to E \xrightarrow{} er(E) \xrightarrow{} \mathrm{F}(E) \to 0.
\]
Then we get a short exact sequence of complexes
\[
0 \to \operatorname{Hom}_{\mathcal{B}}(\mathrm{F}(E),J) \xrightarrow{} \operatorname{Hom}_{\mathcal{B}}(er(E),J) \xrightarrow{} \operatorname{Hom}_{\mathcal{B}}(E,J) \to 0.
\]
Since both $\operatorname{Hom}_{\mathcal{B}}(F(E),J)$ and $\operatorname{Hom}_{\mathcal{B}}(E,J)$ are exact, we have that $\operatorname{Hom}_{\mathcal{B}}(er(E),J)$ is exact. Then
$\operatorname{Hom}_{\mathcal{B}}(e(L),J)$ is exact, and hence $\operatorname{Hom}_{\mathcal{A}}(L, r(J))$ is exact.
That is, $r(J)$ is a complete $\mathcal{A}$-injective resolution such that $r(X)\cong \mathrm{Im}r(d^0)$. We obtain $r(X)\in\mathcal{GI}(\mathcal{A})$.
So $r$ preserves Gorenstein injective objects.
\end{proof}

\begin{prop}\label{prop:2.4}{\it{Assume that for any complete $\mathcal{A}$-injective resolution $J$ and any $I\in \mathcal{I}(\mathcal{B})$, both complexes $p(J)$ and $\operatorname{Hom}_{\mathcal{A}}(i(I),J)$ are exact. Then $p$ preserves Gorenstein injective objects.
}}
\end{prop}
\begin{proof} Let $X\in \mathcal{GI}(\mathcal{A})$. Then there exists a complete $\mathcal{A}$-injective resolution $J$ such that $X \cong \mathrm{Im}d^0$.
Since $p$ preserves injective objects, $p(J)$ is a complex of injective objects in $\mathcal{B}$. By assumption, $p(J)$ is exact, and hence $p(X)\cong \mathrm{Im}p(d^0)$. For any $I\in\mathcal{I}(\mathcal{B})$, we get that $\operatorname{Hom}_{\mathcal{A}}(i(I),J)$ is exact by assumption.
Since $(i,p)$ is an adjoint pair, we have
$$\operatorname{Hom}_\mathcal{B}(I,p(J)) \cong \operatorname{Hom}_\mathcal{A}(i(I), J).$$ Then $\operatorname{Hom}_\mathcal{B}(I,p(J))$ is exact, and hence $p(J)$ is a complete $\mathcal{B}$-injective resolution. We obtain $p(X)\in\mathcal{GI}(\mathcal{B})$. So $p$ preserves Gorenstein injective objects.
\end{proof}

Next, we investigate more concrete sufficient conditions guaranteeing that $p$ preserves Gorenstein injective objects. For this purpose, using right derived functors and the nilpotency of the endofunctor $\mathrm{F}$, we give a sufficient criterion for the hypotheses of Proposition 4.2 to hold.

\begin{prop}\label{prop:2.4}{\it{Assume that $\mathrm{F}$ is nilpotent and that for any complete $\mathcal{A}$-injective resolution $J$, any $I\in \mathcal{I}(\mathcal{B})$, and
any integers $b$, $j\geq 1$, we have $\mathbb{R}^b\mathrm{F}^j(\mathrm{F}(I)) = 0$, and both $\mathrm{F}^j(e(J))$ and $\operatorname{Hom}_{\mathcal{A}}(r\mathrm{F}^b(I),J)$ are exact. Then $p$ preserves Gorenstein injective objects.
}}
\end{prop}
\begin{proof}
Since $\mathrm{F}$ is nilpotent, there exists a positive integer $s$ such that $\mathrm{F}^s=0$. Let $X\in \mathcal{GI}(\mathcal{A})$. Then there exists a complete $\mathcal{A}$-injective resolution $J$ such that $X\cong \mathrm{Im}d^0$.

Claim: $\mathbb{R}^b p(X) = 0$ for any integer $b > s$.

Since $e$ is an exact functor, $e(J)$ is exact and $e(X) \cong \mathrm{Im} e(d^0)$. By assumption, for any integers $b$, $j\geq 1$ and $I\in\operatorname{\mathcal{I}}(\mathcal{B})$, we have $\mathbb{R}^b \mathrm{F}^j(\mathrm{F}(I)) = 0$. It follows from \cite[Lemma 3.13]{PK-2026} that $e(J^n)$ is $\mathrm{F}$-injective for any $J^n \in \mathcal{I}(\mathcal{A})$ and any $n\in\mathbb{Z}$. Then $\mathbb{R}^b \mathrm{F}^j(e(J^n)) = 0$ for any $b$, $j\geq 1$. Thus $e(J^n)$ is $\mathrm{F}^j$-acyclic.
By the acyclicity of $e(J^n)$ with respect to $\mathrm{F}^j$ and the standard result on computing right derived functors via acyclic resolutions, we have
$$
\mathbb{R}^b \mathrm{F}^l(e(X)) \cong \mathrm{H}^{b+1}(\mathrm{F}^l(e(J))).$$
By assumption, $\mathrm{F}^l (e(J))$ is exact. Thus we have $\mathbb{R}^b \mathrm{F}^l(e(X)) = 0$. By \cite[Lemma 3.10]{PK-2026}, we have $\mathbb{R}^b \mathrm{F}(\mathrm{F}^l(e(X))) =0$ for any integer $l \geq 0$. By \cite[Lemma 2.5 (ii)]{PK-2026}, we have
$$
e \mathbb{R}^b r(\mathrm{F}^l(e(X))) \cong \mathbb{R}^b \mathrm{F}(\mathrm{F}^l(e(X)))=0.
$$
Since $e$ is faithful, we obtain $\mathbb{R}^br(\mathrm{F}^l (e(X)))=0$.
We take an injective resolution of $\mathrm{F}^l(e(X))$
$$\Gamma :0\rightarrow \mathrm{F}^l(e(X))\rightarrow I^0\rightarrow I^1 \rightarrow I^2 \rightarrow \cdots.$$
Since $\mathbb{R}^br(\mathrm{F}^l (e(X)))=0$ and $r$ preserves injective objects, we get an injective resolution of $r(\mathrm{F}^l(e(X)))$
$$r(\Gamma) :0\rightarrow r(\mathrm{F}^l(e(X)))\rightarrow r(I^0)\rightarrow r(I^1)\rightarrow r(I^2)\rightarrow\cdots.$$
Applying the functor $p$ to $r(\Gamma)$, we obtain the following complex
$$p(r(\Gamma)):0\to p(r(\mathrm{F}^l(e(X))))\rightarrow p(r(I^0))\rightarrow p(r(I^1))\rightarrow p(r(I^2))\rightarrow\cdots.$$
Since $pr \cong \mathrm{Id}_\mathcal{B}$, we have the following commutative diagram
$$
\xymatrix{
0 \ar[r]
& p(r(\mathrm{F}^l(e(X)))) \ar[r] \ar[d]^{\cong}
& p(r(I^{0})) \ar[r] \ar[d]^{\cong}
& p(r(I^{1})) \ar[r] \ar[d]^{\cong}
& p(r(I^{2})) \ar[r] \ar[d]^{\cong}
& \cdots \\
0 \ar[r]
& \mathrm{F}^l(e(X)) \ar[r]
& I^{0} \ar[r]
& I^{1} \ar[r]
& I^{2} \ar[r]
& \cdots.
}
$$
Then we have
$$
\mathbb{R}^b p(r (\mathrm{F}^l (e(X))))=\mathrm{H}^b(p(r(\Gamma))) \cong \mathrm{H}^b(\Gamma)=0.
$$
By the exact sequences (2.1) and (2.3), we obtain the following short exact sequences
\[
0 \to X \xrightarrow{} re(X) \xrightarrow{} \mathrm{G}(X) \to 0,
\]
\[
0 \to \mathrm{G}(X) \xrightarrow{} r\mathrm{F}e(X) \xrightarrow{} \mathrm{G}^2(X) \to 0,
\]
\[
0 \to \mathrm{G}^2(X) \xrightarrow{} r\mathrm{F}^2e(X) \xrightarrow{} \mathrm{G}^3(X) \to 0,
\]
\[
\vdots
\]
For every integer $t\geq 1$ and every $b>t$, we have the following isomorphisms
\[
\mathbb{R}^b p(X) \cong \mathbb{R}^{b-1} p(\mathrm{G}(X)) \cong \cdots \cong \mathbb{R}^{b-t} p(\mathrm{G}^t(X)).
\]
Since $\mathrm{F}^s = 0$, we have $e \mathrm{G}^s \cong \mathrm{F}^s e=0$ by Lemma 2.3. Since $e$ is faithful, we obtain $\mathrm{G}^s = 0$. Therefore, for any integer $b>s$, we have
\[
\mathbb{R}^b p(X) \cong \mathbb{R}^{b-s} p(\mathrm{G}^s(X)) = 0.
\]
This proves the claim.

Now, consider the complete $\mathcal{A}$-injective resolution $J$ with $X^k\cong \mathrm{Im}d^k$ for any integer $k$. For any integer $m\geq 1$, considering the injective resolution of $X^{k-m}$
\[
0 \to X^{k-m} \xrightarrow{} J^{k-m+1} \xrightarrow{} J^{k-m+2} \xrightarrow{} \cdots \xrightarrow{}  J^{k+1} \xrightarrow{} \cdots,
\]
we obtain $\mathrm{H}^{k+1}(p(J)) = \mathbb{R}^m p(X^{k-m})$. By the above proof, we know that for any $m > s$, $\mathbb{R}^m p(X^{k-m}) = 0$. Then $\mathrm{H}^{k+1}(p(J)) =0$, and hence $p(J)$ is exact.

Next, we show that for any $I \in \operatorname{\mathcal{I}}(\mathcal{B})$, $\operatorname{Hom}_{\mathcal{A}}(i(I), J)$ is exact. By the exact sequences (2.1) and (2.3), as well as $ei \cong \operatorname{Id}_\mathcal{B}$, we obtain the following short exact sequences
\[
0 \to i(I) \xrightarrow{} r(I) \xrightarrow{} \mathrm{G}(i(I)) \to 0,
\]
\[
0 \to \mathrm{G}(i(I)) \xrightarrow{} r\mathrm{F}(I) \xrightarrow{} \mathrm{G}^2(i(I)) \to 0,
\]
\[
\vdots
\]
\[
0 \to \mathrm{G}^{s-2}(i(I)) \xrightarrow{} r\mathrm{F}^{s-2}(I) \xrightarrow{} \mathrm{G}^{s-1}(i(I)) \to 0.
\]
\[
0 \to \mathrm{G}^{s-1}(i(I)) \xrightarrow{} r\mathrm{F}^{s-1}(I) \xrightarrow{} \mathrm{G}^s(i(I)) \to 0.
\]
Since $J$ is a complete $\mathcal{A}$-injective resolution and $r$ preserves injective objects, we get that for any $I \in \operatorname{\mathcal{I}}(\mathcal{B})$, $\operatorname{Hom}_{\mathcal{A}}(r(I), J)$ is exact. Since $\mathrm{G}^s(i(I))=0$, we have
$\mathrm{G}^{s-1}(i(I)) \cong r \mathrm{F}^{s-1} (I)$.
By assumption, when $s\geq 2$, we get that
$$
\operatorname{Hom}_{\mathcal{A}}(\mathrm{G}^{s-1}(i(I)), J) \cong \operatorname{Hom}_{\mathcal{A}}(r \mathrm{F}^{s-1}(I), J)
$$
is exact. Consider the following short exact sequence of complexes
\[
0 \to \operatorname{Hom}_{\mathcal{A}}(\mathrm{G}^{s-1}(i(I)), J) \xrightarrow{} \operatorname{Hom}_{\mathcal{A}}(r\mathrm{F}^{s-2}(I), J) \xrightarrow{} \operatorname{Hom}_{\mathcal{A}}(\mathrm{G}^{s-2}(i(I)), J)\to 0.
\]
By assumption and the acyclicity of $\operatorname{Hom}_{\mathcal{A}}(r(I), J)$,
we have that $\operatorname{Hom}_{\mathcal{A}}(r\mathrm{F}^{s-2}(I), J)$ is exact. Thus $\operatorname{Hom}_{\mathcal{A}}(\mathrm{G}^{s-2}(i(I)), J)$ is exact.
By induction, we obtain that $\operatorname{Hom}_{\mathcal{A}}(i(I), J)$ is exact.
When $s=1$, we get that $i(I)\cong r(I)$. Naturally,
$\operatorname{Hom}_{\mathcal{A}}(i(I), J)\cong\operatorname{Hom}_{\mathcal{A}}(r(I), J)$ is exact. By Proposition 4.2, $p$ preserves Gorenstein injective objects.
\end{proof}

\vskip.2cm
{\bf 4.2. Cocompatible cleft coextensions and concrete examples}

The preceding results provide homological conditions under which the right adjoint functors $r$ and $p$ of $e$ and $i$, respectively, preserve Gorenstein injective objects. This naturally leads to the following question:

Question $2$: Can a unified criterion for the preservation properties in Question 1 be established for cleft coextensions?

To address this question, we introduce the notion of cocompatible cleft coextensions, which provides a unified framework for studying the preservation properties of both functors. We further provide concrete examples in the setting of formal triangular matrix rings.

\begin{df}\label{prop:2.4}{\it{
A cleft coextension $(\mathcal{B},\mathcal{A},i,e,r)$ is called $\mathbf{cocompatible}$ if it satisfies the conditions in Propositions 4.1 and 4.2.
}}
\end{df}

\begin{rem}\label{prop:2.4}{\it{Let $(\mathcal{B},\mathcal{A},i,e,r)$ be cocompatible. By Definition 4.4 and Propositions 4.1 and 4.2, both $r$ and $p$ preserve Gorenstein injective objects. Since $pr\cong\mathrm{Id}_{\mathcal{B}}$, we get that $r$ reflects Gorenstein injective objects. That is, in this case, $X\in\mathcal{GI}(\mathcal{B})$ if and only if $r(X)\in \mathcal{GI}(\mathcal{A})$.
}}
\end{rem}

Motivated by compatible bimodules in \cite[Definition 1.1]{PZ-2013}, cocompatible bimodules over artin algebras in \cite[Definition 1.1]{WY-2017} and generalized cocompatible bimodules in \cite[Definition 4.1]{LXM0-2025}, we introduce the notion of cocompatible bimodules over arbitrary rings.
A $B$-$A$-bimodule $M$ is called a \textit{cocompatible bimodule} if the following two conditions hold:

(1) For any exact complex $J$ of injective left $B$-modules, $\operatorname{Hom}_B(M,J)$ is exact.

(2) For any complete $A$-injective resolution $U$ and any set $\mathcal{S}$, $\operatorname{Hom}_A(\prod\limits_{s\in \mathcal{S}}M^+,U)$ is exact.

We next show how cocompatible cleft coextensions arise in the setting of formal triangular matrix rings.

\begin{prop}\label{exam:2.4}{\it{Let $\Lambda= \begin{pmatrix} A & 0 \\ {}_B M_A & B \end{pmatrix}$ be a formal triangular matrix ring. If $M$ is a cocompatible $B$-$A$-bimodule, then $((A \times B)\text{-}\mathrm{Mod},\Lambda\text{-}\mathrm{Mod},i,e,r)$ is a cocompatible cleft coextension.
}}
\end{prop}
\begin{proof}
Let $(U, V)$ be a complete $A \times B$-injective resolution. Then $U$ is a complete $A$-injective resolution and $V$ is a complete $B$-injective resolution. Since $M$ is a cocompatible $B$-$A$-bimodule, we get that $\operatorname{Hom}_B(M,V)$ is exact. Hence
$\mathrm{F}(U,V) = (\operatorname{Hom}_B(M, V),0 )$ is exact. Let $X$ be an injective $A\times B$-module.
Since every injective $A\times B$-module is a direct summand of a direct product of copies of $((A_A)^+, (B_B)^+)$, we have $X\oplus Y\cong\prod\limits_{s \in \mathcal{S}}(A^+, B^+)$ for some set $\mathcal{S}$. Since $\prod\limits_{s\in\mathcal{S}}(A^+, B^+)\cong(\prod\limits_{s\in\mathcal{S}}A^+, \prod\limits_{s\in\mathcal{S}}B^+)$, we obtain
\[
\begin{aligned}
\operatorname{Hom}_{A \times B}( \mathrm{F}(\textstyle\prod\limits_{s\in\mathcal{S}}(A^+,B^+)),(U,V))
&\cong \operatorname{Hom}_{A \times B}( \mathrm{F}(\textstyle\prod\limits_{s\in\mathcal{S}}A^+,\textstyle\prod\limits_{s\in\mathcal{S}}B^+),
(U,V)) \\
&= \operatorname{Hom}_{A \times B}((\operatorname{Hom}_B(M, \textstyle\prod\limits_{s\in\mathcal{S}}B^+), 0), (U, V) )\\
&\cong \operatorname{Hom}_{A \times B}((\textstyle\prod\limits_{s\in\mathcal{S}}\operatorname{Hom}_B(M,B^+), 0), (U, V) )\\
&\cong \operatorname{Hom}_{A \times B}((\textstyle\prod\limits_{s\in\mathcal{S}}M^+, 0),(U,V)) \\
&\cong \operatorname{Hom}_A(\textstyle\prod\limits_{s\in\mathcal{S}}M^+, U).
\end{aligned}
\]
By assumption, $\operatorname{Hom}_A(\prod\limits_{s \in \mathcal{S}}M^+, U)$ is exact. Then $\operatorname{Hom}_{A \times B}( \mathrm{F}(\prod\limits_{s\in \mathcal{S}}(A^+,B^+)),(U,V))$
is exact, and hence $\operatorname{Hom}_{A \times B}( \mathrm{F}(X),(U,V))$ is exact. Therefore, the conditions in Proposition 4.1 are satisfied.

Since $\mathrm{F}^2(C,D)=\mathrm{F}(\operatorname{Hom}_{B}(M,D) ,0) = 0$ for any $(C,D)\in A \times B$-Mod, we get that $\mathrm{F}$ is nilpotent. For any $(E,L) \in \mathcal{I}(A \times B)$, we have $\mathrm{F}(E,L) = (\operatorname{Hom}_B(M, L),0)$.
Take an injective resolution of $(\operatorname{Hom}_B(M, L),0)$
\[
0 \to (\operatorname{Hom}_B(M,L),0) \xrightarrow{} (I_{A}^{0},0) \xrightarrow{} (I_{A}^{1},0) \xrightarrow{} (I_{A}^{2},0)\to \cdots.
\]
For any integer $j\geq 1$, the complex
\[
0 \to \mathrm{F}^j(I_{A}^{0},0) \xrightarrow{} \mathrm{F}^j(I_{A}^{1},0) \xrightarrow{} \mathrm{F}^j(I_{A}^{2},0)\to \cdots
\]
is the zero complex. Thus, for any integer $k\geq 1$, we have
$\mathbb{R}^k\mathrm{F}^j(\mathrm{F}(E,L))=0$.

Let $\Upsilon$ be a complete $\Lambda$-injective resolution. By \cite[Corollary 3.4.7]{PKAT-2017}, we can write
\[
\Upsilon:\cdots \xrightarrow{}
(J^l\oplus\operatorname{Hom}_B(M, K^l),K^l,(0,1))
\xrightarrow{(\varphi^{l},d^{l})}
(J^{l+1}\oplus\operatorname{Hom}_B(M,K^{l+1}),K^{l+1},(0,1))
\xrightarrow{} \cdots,
\]
where $J^{l} \in \mathcal{I}(\mathcal{A}),~K^{l} \in \mathcal{I}(\mathcal{B})$ and $\varphi^l = \begin{pmatrix} \delta^l & \sigma^l \\ 0 & \operatorname{Hom}_B(M, d^l) \end{pmatrix}$ for any $l\in \mathbb{Z}$. Then we have an exact complex $K$ of injective left $B$-modules and an exact complex $\Omega$, where
\[
K:\cdots \xrightarrow{}K^{l-1}\xrightarrow{d^{l-1}}
K^l\xrightarrow{d^{l}}K^{l+1}\xrightarrow{d^{l+1}}K^{l+2}\xrightarrow{} \cdots,
\]
\[
\Omega:\cdots \xrightarrow{}
J^l\oplus\operatorname{Hom}_B(M,K^l)\xrightarrow{\varphi^{l}}
J^{l+1}\oplus\operatorname{Hom}_B(M,K^{l+1})\xrightarrow{\varphi^{l+1}}
J^{l+2}\oplus\operatorname{Hom}_B(M, K^{l+2})\xrightarrow{} \cdots.
\]
Further, we have a complex $J$ of injective left $A$-modules
\[
J:\cdots \xrightarrow{}J^{l-1}\xrightarrow{\delta^{l-1}}
J^l\xrightarrow{\delta^{l}}J^{l+1}\xrightarrow{\delta^{l+1}}J^{l+2}\xrightarrow{} \cdots.
\]
Note that $p(\Upsilon)=(J,K)$.
Next, we consider the complex
$$
\mathrm{F}(e(\Upsilon)):\cdots \to (\mathrm{Hom}_B(M,K^{l-1}), 0) \to (\mathrm{Hom}_B(M,K^l), 0) \to (\mathrm{Hom}_B(M,K^{l+1}), 0) \to \cdots.
$$
Since $M$ is a cocompatible $B$-$A$-bimodule, we have that $\operatorname{Hom}_B(M, K)$ is exact. So $\mathrm{F}(e(\Upsilon))$ is exact. For any integer $m\geq 2$, since  $\mathrm{F}^2=0$, it is obvious that $\mathrm{F}^m(e(\Upsilon))=0$ is exact. For any set $\mathcal{S}$, we have
\[
\begin{aligned}
r\mathrm{F}(\textstyle\prod\limits_{s\in\mathcal{S}}(A^+,B^+)) &\cong r\mathrm{F}( \textstyle\prod\limits_{s\in\mathcal{S}}A^+,\textstyle\prod\limits_{s\in\mathcal{S}}B^+) \\
&= ( \mathrm{Hom}_B(M, \textstyle\prod\limits_{s\in\mathcal{S}}B^+), 0, 0) \\
&\cong ( \textstyle\prod\limits_{s\in\mathcal{S}}\mathrm{Hom}_B(M, B^+), 0, 0) \\
&\cong (\textstyle\prod\limits_{s\in\mathcal{S}}M^+, 0, 0) \\
&= i(\textstyle\prod\limits_{s\in\mathcal{S}}M^+, 0),
\end{aligned}
\]
and hence
\[
\begin{aligned}
\mathrm{Hom}_\Lambda (r\mathrm{F}(\textstyle\prod\limits_{s\in\mathcal{S}}(A^+,B^+)), \Upsilon)
&\cong\mathrm{Hom}_\Lambda( i(\textstyle\prod\limits_{s\in\mathcal{S}}M^+, 0), \Upsilon) \\
&\cong \mathrm{Hom}_{A \times B}( (\textstyle\prod\limits_{s\in\mathcal{S}}M^+, 0), p(\Upsilon)) \\
&= \mathrm{Hom}_{A \times B}( (\textstyle\prod\limits_{s\in\mathcal{S}}M^+, 0), (J, K)) \\
&\cong \mathrm{Hom}_A(\textstyle\prod\limits_{s\in\mathcal{S}}M^+, J).
\end{aligned}
\]
Consider the short exact sequence of complexes of $A$-modules
\[
0 \to J \xrightarrow{(\begin{smallmatrix}1\\0\end{smallmatrix})} \Omega \xrightarrow{(0,1)} \operatorname{Hom}_B(M, K) \to 0.
\]
Since $\Omega$ and $\operatorname{Hom}_B(M, K)$ are exact, we get that $J$ is exact. For any $E\in \mathcal{I}(A)$, we have
\[
\operatorname{Hom}_A(E,J) \cong \operatorname{Hom}_{A \times B}( (E, 0),(J, K)) = \operatorname{Hom}_{A \times B}( (E, 0), p(\Upsilon))
\]
and $(E,0,0)\in \mathcal{I}(\Lambda)$. By the adjunction of the pair $(i, p)$, we obtain
\[
\operatorname{Hom}_{A \times B}((E, 0),p(\Upsilon))\cong \operatorname{Hom}_\Lambda ( i(E, 0),\Upsilon) =\operatorname{Hom}_\Lambda( (E, 0, 0),\Upsilon).
\]
Since $\Upsilon$ is a complete $\Lambda$-injective resolution, we obtain that $\operatorname{Hom}_\Lambda((E,0,0),\Upsilon)$ is exact. Then $\operatorname{Hom}_A(E,J)$ is exact, and hence $J$ is a complete $A$-injective resolution. Since $M$ is a cocompatible $B$-$A$-bimodule, we get that
$\mathrm{Hom}_A(\textstyle\prod\limits_{s\in\mathcal{S}}M^+, J)$ is exact.
So $\operatorname{Hom}_\Lambda(r\mathrm{F}(
\textstyle\prod\limits_{s\in\mathcal{S}}(A^+,B^+)),\Upsilon) $ is exact.
Thus, for any injective $A\times B$-module $X$, $\operatorname{Hom}_\Lambda(r\mathrm{F}(X),\Upsilon)$ is exact.
For any integer $m\geq 2$, since $\mathrm{F}^2=0$, it is obvious that
$\operatorname{Hom}_\Lambda(r\mathrm{F}^m(X),\Upsilon)$ is exact.
By the proof of Proposition 4.3, the conditions in Proposition 4.2 are satisfied.
Therefore, $((A \times B)\text{-Mod},\Lambda\text{-Mod},i,e,r)$ is a cocompatible cleft coextension.
\end{proof}

We now present three concrete examples of cocompatible cleft coextensions.

\begin{exa}\label{rem:6.4}{\rm{Let $R$ be a ring. Consider the formal triangular matrix ring $\Lambda={\begin{pmatrix}R&0\\R&R\end{pmatrix}}$. There is a cleft coextension of  $(R\times R)\text{-}\mathrm{Mod}$ as in Remark 3.2
$$
\xymatrix{
(R\times R)\text{-}\mathrm{Mod} \ar[r]^{\quad i} & \Lambda\text{-}\mathrm{Mod} \ar@/^1.7pc/[l]^{p} \ar[r]^{e\qquad} & (R\times R)\text{-}\mathrm{Mod}. \ar@/^1.7pc/[l]^{r} \ar@(ur,ul)_{\mathrm{F}}
}
$$
Note that $_RR_R$ is a cocompatible $R$-$R$-bimodule. By Proposition 4.6, the above cleft coextension is cocompatible. It follows from Remark 4.5 that both $r$ and $p$ preserve Gorenstein injective modules, and $r$ reflects Gorenstein injective modules. That is, $G_1$ and $G_2$ are Gorenstein injective left $R$-modules if and only if $r(G_1,G_2)\cong(G_1\oplus G_2,G_2,(0,1))$
is a Gorenstein injective left $\Lambda$-module.
Moreover, if $(X,Y,f)$ is a Gorenstein injective left $\Lambda$-module, then
$p(X,Y,f)=(\mathrm{Ker}f,Y)$
is a Gorenstein injective left $(R\times R)$-module.
}}
\end{exa}

\begin{exa}\label{rem:6.4}{\rm{Let $k$ be a field and $A=k[x]/(x^2)$. Consider the formal triangular matrix ring $\Lambda={\begin{pmatrix}A&0\\_kA_A&k\end{pmatrix}}$.
There is a cleft coextension of $(A\times k)\text{-}\mathrm{Mod}$ as in Remark 3.2
$$
\xymatrix{
(A\times k)\text{-}\mathrm{Mod} \ar[r]^{\quad i} & \Lambda\text{-}\mathrm{Mod} \ar@/^1.7pc/[l]^{p} \ar[r]^{e\qquad} & (A\times k)\text{-}\mathrm{Mod}. \ar@/^1.7pc/[l]^{r} \ar@(ur,ul)_{\mathrm{F}}
}
$$
On the one hand, since $_kA$ is a $k$-vector space, we get that $\operatorname{Hom}_k(_kA,-)$ is exact. On the other hand, since $A_A$ is free, we get that $(A_A)^+$ is an injective left $A$-module. So $\textstyle\prod\limits_{s\in\mathcal{S}}(A_A)^+$ is injective for any set $\mathcal{S}$.
Thus for any complete $A$-injective resolution $J$,
$\operatorname{Hom}_A(\textstyle\prod\limits_{s\in\mathcal{S}}(A_A)^+,J)$ is exact.
Then $_kA_A$ is cocompatible. By Proposition 4.6, the above cleft coextension is cocompatible. It follows from Remark 4.5 that both $r$ and $p$ preserve Gorenstein injective modules, and $r$ reflects Gorenstein injective modules. Since $A$ is a quasi-Frobenius ring, we know that every left $A$-module is Gorenstein injective. Since every $k$-vector space is injective, we know that it is Gorenstein injective. Hence for any left $A$-module $G_1$ and any $k$-vector space $G_2$, $r(G_1,G_2)=(G_1\oplus \operatorname{Hom}_k(A,G_2),G_2,(0,1))$
is a Gorenstein injective left $\Lambda$-module.
}}
\end{exa}

\begin{exa}\label{rem:6.4}{\rm{Let $k$ be an algebraically closed field, and let $Q$ be the quiver
\[
\begin{tikzpicture}[baseline=(current bounding box.center),>=stealth,
  every node/.style={inner sep=2pt}]
\node (one) at (0,0) {$1$};
\node (two) at (3,0) {$2$};
\node (three) at (1.5,1.7) {$3$};
\draw[->] (three) -- node[above left] {$c$} (one);
\draw[->] (two) -- node[above right] {$b$} (three);
\draw[->] (one) to[bend left=12] node[above] {$a'$} (two);
\draw[->] (one) to[bend right=17] node[below] {$a$} (two);
\end{tikzpicture}.
\]
Put $A=(kQ/\langle ab,bc,ca\rangle)^{\mathrm{op}}$. Then $A$ is a gentle algebra, and hence $A$ is Gorenstein by \cite{CI-2005}. For each vertex $i$, we write $e_i$, $S_i$ and $I_i$ for the corresponding primitive idempotent of $A$, simple $A$-module and indecomposable injective $A$-module, respectively.
Consider the left $A$-module $V$, represented by
\[
V=\begin{tikzpicture}[baseline=(current bounding box.center),>=stealth,
 every node/.style={inner sep=2pt}]
\node (one) at (0,0) {$k$};
\node (two) at (2.8,0) {$k$};
\node (three) at (1.4,1.5) {$k$};
\draw[->] (three) -- node[above left] {$1$} (one);
\draw[->] (two) -- node[above right] {$0$} (three);
\draw[->] (one) to[bend left=12] node[above] {$1$} (two);
\draw[->] (one) to[bend right=17] node[below] {$0$} (two);
\end{tikzpicture}.
\]
Then $V$ has a three-periodic minimal injective coresolution
\[
0\rightarrow V\rightarrow I_2\rightarrow I_1
\rightarrow I_3\rightarrow I_2\rightarrow I_1
\rightarrow I_3\rightarrow\cdots,
\]
whose cosyzygies satisfy $\Omega^{-3t}(V)\cong V$, $\Omega^{-3t-1}(V)\cong S_1$ and
$\Omega^{-3t-2}(V)\cong S_3$ for any integer $t\geq0$.
By periodicity, we can splice copies of this sequence together to obtain a bi-infinite exact complex of finitely generated injective $A$-modules. Since $A$ is Gorenstein, every exact complex of injective $A$-modules is a complete $A$-injective resolution. Then $V,~S_1,~S_3\in\mathcal{GI}(A)$. Note that $\mathcal{GI}(k)=k\text{-}\mathrm{Mod}$ and $\mathcal{GI}(A)=
\mathrm{Add}(I_1\oplus I_2\oplus I_3\oplus V\oplus S_1\oplus S_3)$.

Next, we consider the formal triangular matrix ring $\Lambda={\begin{pmatrix}A&0\\_k(e_1A)_{A}&k\end{pmatrix}}$. There is a cleft coextension of $(A\times k)\text{-}\mathrm{Mod}$ as in Remark 3.2
$$
\xymatrix{
(A\times k)\text{-}\mathrm{Mod} \ar[r]^{\quad i} & \Lambda\text{-}\mathrm{Mod} \ar@/^1.7pc/[l]^{~~p} \ar[r]^{e\qquad} & (A\times k)\text{-}\mathrm{Mod}. \ar@/^1.7pc/[l]^{r} \ar@(ur,ul)_{\mathrm{F}}
}
$$
We know that $\Lambda$ is a basic algebra and its quiver $Q_{\Lambda}$ is
$$
\begin{tikzpicture}[baseline=(current bounding box.center),>=stealth,
  every node/.style={inner sep=2pt}]
\node (one) at (0,0) {$1$};
\node (two) at (3,0) {$2$};
\node (three) at (1.5,1.7) {$3$};
\node (four) at (-2.5,0) {$4$};
\draw[->] (three) -- node[above left] {$c$} (one);
\draw[->] (two) -- node[above right] {$b$} (three);
\draw[->] (one) to[bend left=12] node[above] {$a'$} (two);
\draw[->] (one) to[bend right=17] node[below] {$a$} (two);
\draw[<-] (four) -- node[above] {$d$} (one);
\end{tikzpicture}
$$
with relations $ab=bc=ca=0$. Moreover, $\Lambda$ is of wild representation type, since the quotient algebra $\Lambda/\Lambda e_3\Lambda$ is a wild hereditary algebra.
Since $_k(e_1A)$ is a $k$-vector space, we get that $\operatorname{Hom}_k(_k(e_1A),-)$ is exact. Since $(e_1A)_{A}$ is a direct summand of $A_A$, it is projective. Hence $((e_1A)_{A})^+$ is an injective left $A$-module. So $\textstyle\prod\limits_{s\in\mathcal{S}}((e_1A)_{A})^+$ is injective for any set $\mathcal{S}$.
Thus for any complete $A$-injective resolution $J$,
$\operatorname{Hom}_A(\textstyle\prod\limits_{s\in\mathcal{S}}((e_1A)_{A})^+,J)$ is exact.
Then $_k(e_1A)_{A}$ is cocompatible. By Proposition 4.6, the above cleft coextension is cocompatible. It follows from Remark 4.5 that both $r$ and $p$ preserve Gorenstein injective modules, and $r$ reflects Gorenstein injective modules. Hence for any $k$-vector space $G_2$, $G_1\in\mathrm{Add}(I_1\oplus I_2\oplus I_3\oplus V\oplus S_1\oplus S_3)$ if and only if $r(G_1,G_2)=(G_1\oplus \operatorname{Hom}_k(e_1A,G_2),G_2,(0,1))$
is a Gorenstein injective left $\Lambda$-module.
Moreover, for any Gorenstein injective left $\Lambda$-module $(X,Y,f)$,
$p(X,Y,f)=(\mathrm{Ker}f,Y)$ is a Gorenstein injective left $(A\times k)$-module.
}}
\end{exa}

\section{Coperfectness and cocompatibility}

In this section, we show that the coperfectness and nilpotency of the functor $\mathrm{F}$ together provide a sufficient condition for the cocompatibility of cleft coextensions. We also give an example showing that this condition is not necessary.

\vskip.2cm
{\bf 5.1. A sufficient condition for cocompatibility of cleft coextensions}

\begin{prop}\label{prop:2.4}{\it{
If $\mathrm{F}$ is coperfect and nilpotent, then $(\mathcal{B},\mathcal{A},i,e,r)$ is cocompatible.
}}
\end{prop}
\begin{proof}
Let $J$ be a complete $\mathcal{B}$-injective resolution with $X^j\cong \mathrm{Im} d^j$. For any integers $k\in \mathbb{Z}$ and $l \geq 1$, consider the injective resolution of $X^{k-l}$
\[
0 \to X^{k-l} \xrightarrow{} J^{k-l+1} \xrightarrow{} J^{k-l+2} \xrightarrow{} \cdots \xrightarrow{} J^{k} \xrightarrow{} J^{k+1} \xrightarrow{} \cdots.
\]
Then we obtain $\mathrm{H}^{k+1}(\mathrm{F}(J)) = \mathbb{R}^l \mathrm{F}(X^{k-l})$. Since $\mathrm{F}$ is coperfect, there exists an integer $n\geq 1$ such that $\mathbb{R}^a \mathrm{F}^b = 0$ for any integers $a$, $b\geq 1$ with $a+b\geq n+1$. Then we have
$\mathrm{H}^{k+1}(\mathrm{F}(J)) = \mathbb{R}^n \mathrm{F}(X^{k-n})=0$.
So $\mathrm{F}(J)$ is exact. Since $\mathrm{F}$ is coperfect again, we have $\mathrm{id}_{\mathcal{B}}\mathrm{F}(I)<\infty$ for any $I\in \mathrm{\mathcal{I}}(\mathcal{B})$. Then we have $\mathrm{Ext}_{\mathcal{B}}^1(\mathrm{F}(I), X^j)=0$, and hence $\mathrm{Hom}_{\mathcal{B}}(\mathrm{F}(I), J)$ is exact.
Therefore, the conditions in Proposition 4.1 are satisfied.

Now, let $(K,\sigma)$ be a complete $\mathcal{A}$-injective resolution with $Y^j \cong \mathrm{Im}\sigma^j$. Since $e$ is an exact functor, we get that $e(K)$ is exact and $e(Y^j) \cong \mathrm{Im}e(\sigma^j)$. Since $\mathrm{F}$ is coperfect, for any
$k$, $l\geq 1$ and any $I \in \mathrm{\mathcal{I}}(\mathcal{B})$, we have $\mathbb{R}^k \mathrm{F}^l(\mathrm{F}(I)) = 0$. It follows from \cite[Lemma 3.13]{PK-2026} that for any $j\in\mathbb{Z}$, $e(K^j)$ is $\mathrm{F}$-injective. Then $\mathbb{R}^k\mathrm{F}^l(e(K^j))=0$ for any $k$, $l\geq 1$. Thus $e(K^j)$ is $\mathrm{F}^l$-acyclic. By the acyclicity of $e(K^j)$ with respect to $\mathrm{F}^l$ and the standard result on computing right derived functors via acyclic resolutions, we have
$\mathrm{H}^{j+1}\mathrm{F}^l(e(K))\cong \mathbb{R}^k \mathrm{F}^l(e(Y^{j-k}))$.
Since $\mathrm{F}$ is coperfect, we have $\mathbb{R}^k \mathrm{F}^l = 0$ for any $k+l \geq n+1$. When $k$ is sufficiently large, that is, $k\geq n-l+1$, we have
$\mathrm{H}^{j+1}\mathrm{F}^l(e(K))\cong \mathbb{R}^k \mathrm{F}^l(e(Y^{j-k})) = 0$.
So $\mathrm{F}^l(e(K))$ is exact.

Since $\mathrm{F}$ is coperfect, we have $\mathbb{R}^s \mathrm{F}^t(\mathrm{F}(I))=0$ and $\mathrm{id}_{\mathcal{B}}\mathrm{F}(I)<\infty$ for any $s$, $t\geq 1$ and any $I\in\mathrm{\mathcal{I}}(\mathcal{B})$. Assume that $\mathrm{id}_{\mathcal{B}}\mathrm{F}(I)=m<\infty$. Then there exists an injective resolution of $\mathrm{F}(I)$
\[
0 \to \mathrm{F}(I) \xrightarrow{} I^0 \xrightarrow{} I^1 \xrightarrow{} \cdots \xrightarrow{} I^{m-1} \xrightarrow{} I^m \to 0.
\]
Since $\mathbb{R}^s \mathrm{F}^t(\mathrm{F}(I)) = 0$, we have the following exact sequence
\[
0 \to \mathrm{F}^2(I) \xrightarrow{} \mathrm{F}(I^0) \xrightarrow{} \mathrm{F}(I^1) \xrightarrow{} \cdots \xrightarrow{} \mathrm{F}(I^{m-1}) \xrightarrow{} \mathrm{F}(I^m) \to 0.
\]
Since each $\mathrm{id}_{\mathcal{B}}\mathrm{F}(I^u)< \infty$ for $0\leq u\leq m$, we have $\mathrm{id}_{\mathcal{B}}\mathrm{F}^2(I)< \infty$. It follows from \cite[Lemma 3.9]{PK-2026} that $\mathbb{R}^s \mathrm{F}(\mathrm{F}^t(I)) = 0$.
Repeating this process, we obtain that $\mathrm{id}_{\mathcal{B}}\mathrm{F}^t(I)<\infty$. It follows from \cite[Lemma 2.5 (ii)]{PK-2026} that we have
$e \mathbb{R}^s r(\mathrm{F}^t(I)) \cong \mathbb{R}^s \mathrm{F}(\mathrm{F}^t(I)) =0$.
Since $e$ is faithful, we obtain $\mathbb{R}^s r(\mathrm{F}^t(I)) = 0$. Since $r$ preserves injective objects and $\mathbb{R}^s r(\mathrm{F}^t(I)) = 0$, we obtain that $\mathrm{id}_{\mathcal{A}}r(\mathrm{F}^t(I))< \infty$ for any $t\geq 1$. Then we have $\mathrm{Ext}_{\mathcal{A}}^1(r(\mathrm{F}^t(I)), Y^j)=0$, and hence $\mathrm{Hom}_{\mathcal{A}}(r(\mathrm{F}^t(I)),K)$ is exact.
By the proof of Proposition 4.3, the conditions in Proposition 4.2 are satisfied.
Therefore, $(\mathcal{B},\mathcal{A},i,e,r)$ is a cocompatible cleft coextension.
\end{proof}

\begin{cor}\label{prop:2.4}{\it{
If $\mathrm{F}$ is coperfect and nilpotent, then both $r$ and $p$ preserve Gorenstein injective objects, and $X\in\mathcal{GI}(\mathcal{B})$ if and only if $r(X)\in \mathcal{GI}(\mathcal{A})$.
}}
\end{cor}
\begin{proof} By Proposition 5.1 and Remark 4.5, we get that both $r$ and $p$ preserve Gorenstein injective objects, and $X\in\mathcal{GI}(\mathcal{B})$ if and only if $r(X)\in \mathcal{GI}(\mathcal{A})$.
\end{proof}

\begin{rem}\label{prop:2.4}{\it{
$(1)$ Assume that $\mathrm{F}$ is coperfect and nilpotent. By Corollary 5.2, to restrict $p$ and $r$ to corresponding subcategories of Gorenstein injective objects, we immediately recover the result of \cite[Corollary 7.20]{PK-2026} via the cocompatibility of cleft coextensions. In our result, the condition that there exists a non-negative integer $d$ such that $\mathrm{id}_\mathcal{B}\mathrm{F}(I)\leq d$ for all $I\in\mathrm{\mathcal{I}}(\mathcal{B})$ in \cite[Corollary 7.20]{PK-2026} is not needed. Since $\mathrm{F}$ is a coperfect functor, we have $\mathrm{id}_\mathcal{B} \mathrm{F}(I)<\infty$ for any $I\in\mathrm{\mathcal{I}}(\mathcal{B})$.
However, we also observe that, in certain special cases, $\mathrm{id}_\mathcal{B} \mathrm{F}(I)<\infty$ for any $I\in\mathrm{\mathcal{I}}(\mathcal{B})$ if and only if there exists a non-negative integer $d$ such that $\mathrm{id}_\mathcal{B}\mathrm{F}(I)\leq d$ for all $I\in\mathrm{\mathcal{I}}(\mathcal{B})$. For example, assume that $\mathrm{F}$ preserves infinite direct products and $\mathcal{B}=R\text{-}\mathrm{Mod}$. The sufficiency of this assertion is trivial. Conversely, suppose no such non-negative integer $d$ exists. Then for any non-negative integer $n$, there exists $I_n\in \mathrm{\mathcal{I}}(\mathcal{B})$ such that $\mathrm{id}_\mathcal{B} \mathrm{F}(I_n)>n$. Let $E=\textstyle\prod\limits_{n\in\mathbb{N}}I_n$. We know that $E$ is injective. Then $\mathrm{F}(E)\cong
\textstyle\prod\limits_{n\in\mathbb{N}}\mathrm{F}(I_n)$, and hence $$\mathrm{id}_\mathcal{B}\mathrm{F}(E)=
\mathrm{id}_\mathcal{B}\textstyle\prod\limits_{n\in\mathbb{N}}\mathrm{F}(I_n)
=\mathrm{sup}\{\mathrm{id}_\mathcal{B}\mathrm{F}(I_n)|n\in\mathbb{N}\} = \infty$$
by \cite[p. 123, Exercise 7]{HCSE-1956}.
This yields a contradiction. So there exists a non-negative integer $d$ such that $\mathrm{id}_\mathcal{B}\mathrm{F}(I)\leq d$ for all $I\in\mathrm{\mathcal{I}}(\mathcal{B})$. In other words, our conditions coincide with those of \cite[Corollary 7.20]{PK-2026}.

$(2)$ The converse of Proposition 5.1 fails. Indeed, Example 5.4 gives a cocompatible cleft coextension for which $\mathrm{F}$ is coperfect but not nilpotent.
}}
\end{rem}

\vskip.2cm
{\bf 5.2. A counterexample arising from polynomial rings}

\begin{exa}\label{prop:2.4}{\rm{
Let $R[x]$ be a polynomial ring. By Section 3.4, $(R\text{-}\mathrm{Mod},R[x]\text{-}\mathrm{Mod},i,e,r)$ is a cleft coextension, where $i(X)=(X,0)$, $e(X,\alpha)=X$, $p(X,\alpha)=\mathrm{Ker}\alpha$, $r(X)=(X^{\mathbb{N}},v)$, with $v(x_1,x_2,x_3,\cdots)=(x_2,x_3,x_4,\cdots)$ and $\mathrm{F}(X)= X^{\mathbb{N}-1}$. Note that $\mathrm{F}$ is an exact functor and preserves injective left $R$-modules. We first prove that $(R\text{-}\mathrm{Mod},R[x]\text{-}\mathrm{Mod},i,e,r)$ is cocompatible.

Let $J$ be a complete $R$-injective resolution. For any injective left $R$-module $I$, we have an injective left $R$-module $\mathrm{F}(I)$. Thus $\mathrm{F}(J)$ and $\mathrm{Hom}_R(\mathrm{F}(I),J)$ are exact. Therefore, the conditions of Proposition 4.1 are satisfied. Let
$$\Delta:\cdots\rightarrow(E^{-1},g^{-1})\rightarrow(E^{0},g^{0})\rightarrow(E^{1},g^{1})\rightarrow (E^{2},g^{2})\rightarrow\cdots$$
be a complete $R[x]$-injective resolution. By \cite[Corollary 2.7 (1)]{LXM-2026} and \cite[Lemma 2.8 (1)]{LXM-2026}, we have $\mathrm{pd}_{R[x]}i(R)\leq 1$. It follows from \cite[Lemma 2.5]{EEE-2014} that $\mathrm{Hom}_{R[x]}(i(R),
\Delta)$ is exact. Since $(i,p)$ is an adjoint pair, $$\mathrm{Hom}_{R[x]}(i(R),(E^i,g^i))\cong
\mathrm{Hom}_R(R,\mathrm{Ker}g^i)\cong\mathrm{Ker}g^i.$$
Thus we obtain the exact complex of injective left $R$-modules
$$p(\Delta):\cdots\rightarrow\mathrm{Ker}g^{-1}\rightarrow\mathrm{Ker}g^0\rightarrow\mathrm{Ker}
g^1\rightarrow\mathrm{Ker}g^2\rightarrow\cdots.$$
By \cite[Corollary 2.7 (2)]{LXM-2026}, $r(I)$ is an injective left $R[x]$-module for any injective left $R$-module $I$.
By \cite[Lemma 2.8 (2)]{LXM-2026}, there exists a short exact sequence in $R[x]\text{-}\mathrm{Mod}$
$$0\rightarrow i(I)\rightarrow r(I)\rightarrow r(I)\rightarrow0.$$
This induces a short exact sequence of complexes
$$0\rightarrow\mathrm{Hom}_{R[x]}(r(I),\Delta)\rightarrow\mathrm{Hom}_{R[x]}(r(I),\Delta)\rightarrow \mathrm{Hom}_{R[x]}(i(I),\Delta)\rightarrow0.$$
Since $\Delta$ is a complete $R[x]$-injective resolution, we get that $\mathrm{Hom}_{R[x]}(r(I),\Delta)$ is exact. Then $\mathrm{Hom}_{R[x]}(i(I),\Delta)$ is exact. Hence, the conditions of Proposition 4.2 are satisfied. So $(R\text{-}\mathrm{Mod},R[x]\text{-}\mathrm{Mod},i,e,r)$ is cocompatible.

It follows from Remark 4.5 that $r$ and $p$ preserve Gorenstein injective modules. For all integers $j$, $k\geq1$, we have $\mathbb{R}^{j}\mathrm{F}^{k}(\mathrm{F}(I))=0$. For integer $1$, $\mathbb{R}^{j}\mathrm{F}^{k}=0$ for all integers $j$, $k\geqslant1$ with $j+k\geq 2$. Moreover, $\mathrm{id}_{R}\mathrm{F}(I)=0$. Then $\mathrm{F}$ is a coperfect functor. On the other hand, $\mathrm{F}(X)=X^{\mathbb{N}-1}\neq 0$ for any $0\neq X\in R\text{-}\mathrm{Mod}$. So $\mathrm{F}$ is not nilpotent.
}}
\end{exa}

\section{Characterization of Gorenstein injective objects over cleft coextensions}

For a cocompatible cleft coextension $(\mathcal{B},\mathcal{A},i,e,r)$,
the right adjoint $p$ of $i$ sends Gorenstein injective objects of $\mathcal{A}$ to Gorenstein injective objects of $\mathcal{B}$. This raises a natural question.

Question $3$: Given an object $X\in\mathcal{A}$ such that $p(X)$ is Gorenstein injective, under what additional conditions is $X$ Gorenstein injective?

We show that if $X$ is Gorenstein injective,
then the complex associated with $X$ is exact at $\mathrm{F}e(X)$.
When the natural transformation $\zeta:\mathrm{F}\to \mathrm{F}^2$ is zero, this exactness condition and the Gorenstein injectivity of $p(X)$ together characterize Gorenstein injectivity of $X$.

To describe this complex, we recall the following two exact sequences from (2.1) and (2.2).
$$
0 \xrightarrow{} \operatorname{Id}_{\mathcal{A}} \xrightarrow{\mu} re \xrightarrow{\lambda} \mathrm{G} \xrightarrow{} 0,
$$
$$
0 \xrightarrow{} \operatorname{Id}_{\mathcal{B}} \xrightarrow{} er \mathrel{\mathop{\rightleftarrows}\limits^{\nu}_{\nu'}} \mathrm{F} \xrightarrow{} 0,
$$
where $\mu$, $\lambda$, $\nu$ and $\nu'$ are natural transformations. Then for any $X \in \mathcal{A}$, we obtain the following long exact sequence from (2.1)
$$
\xymatrix{
0 \ar[r] & X \ar[r]^{\mu_X} & re(X) \ar[rr]^{\widetilde{\alpha}_X} \ar@{->>}[rd]_{\lambda_X} & & re\mathrm{G}(X) \ar[rr]^{\widetilde{\beta}_X} \ar@{->>}[rd]_{\lambda_{\mathrm{G}(X)}} & & re\mathrm{G}^2(X) \ar[r] & \cdots.\\
& & & \mathrm{G}(X) \ar@{^(->}[ru]^{\mu_{\mathrm{G}(X)}} && \mathrm{G}^2(X) \ar@{^(->}[ru]^{\mu_{\mathrm{G}^2(X)}} & &
}
$$
By $pr \cong \mathrm{Id}_{\mathcal{B}}$ and $e \mathrm{G}^n \cong \mathrm{F}^n e$ for any $n \ge 1$, we get the following complex
$$
\xymatrix{
0 \ar[r] & p(X) \ar[r]^{p(\mu_X)} & e(X) \ar[rr]^{\alpha_X}  \ar[dr]_{p(\lambda_X)} & & \mathrm{F}e(X) \ar[rr]^{\beta_X} \ar[dr]_{p(\lambda_{G(X)})} & & F^2e(X) \ar[r]  & \cdots,\\
& & & p\mathrm{G}(X) \ar@{^(->}[ru]^{p(\mu_{\mathrm{G}(X)})} && p\mathrm{G}^2(X) \ar@{^(->}[ru]^{p(\mu_{\mathrm{G}^2(X)})} & &
}
$$
where $p(\lambda_X)$ and $p(\lambda_{\mathrm{G}^n(X)})$ are not necessarily epimorphisms.

By \cite[Remark 2.7 (2)]{AB-2000}, $\mathcal{A}$ is equivalent to a $\zeta$-coextension of some category. By the dual of \cite[Theorem 2.6]{AB-2000}, the $\zeta$-coextension is actually $\mathrm{F}\rtimes_\zeta\mathcal{B}$, that is, $\mathcal{A}\simeq\mathrm{F}
\rtimes_\zeta\mathcal{B}$, where $\zeta:\mathrm{F}\rightarrow\mathrm{F}^2$ is a coassociative natural transformation induced by the composition below
$$\mathrm{F}(B) \xrightarrow{\nu'}er(B)\xrightarrow{e\mu_{r(B)}}erer(B) \xrightarrow{er\nu_B}er\mathrm{F}(B) \xrightarrow{\nu_{\mathrm{F}B}}\mathrm{F}^2(B)$$
for any $B\in\mathcal{B}$. Following the dual construction in the proof of
\cite[Theorem 2.6]{AB-2000}, the equivalence $\Omega:\mathcal{A}\rightarrow\mathrm{F}
\rtimes_\zeta\mathcal{B}$ is given by $\Omega(A)=(e(A),\nu_{e(A)}e(
\mu_A))$ for any $A\in\mathcal{A}$, and $\Omega(a)=e(a)$ for any morphism $a:A\rightarrow A'$ in $\mathcal{A}$. Moreover, under this equivalence, the functors associated with the given cleft coextension correspond, up to natural isomorphism, to the standard functors associated with $\mathrm{F}\rtimes_\zeta\mathcal{B}$. More precisely, we have
$$\Omega i\cong i',~e\Omega^{-1}\cong e',~\Omega r\cong r',~p\Omega^{-1}\cong p',~\Omega\mathrm{G}\Omega^{-1}\cong\mathrm{G}',$$
where $\Omega^{-1}$ is the quasi-inverse of $\Omega$,  $\mathrm{G}':\mathrm{F}\rtimes_\zeta\mathcal{B}\to\mathrm{F}\rtimes_\zeta\mathcal{B}$ is an endofunctor and $e'$, $i'$, $r'$ and $p'$ are the corresponding functors in the cleft coextension $(\mathcal{B},\mathrm{F}\rtimes_\zeta\mathcal{B},i',e',r')$ detailed in Section 3.1.

We first give a useful lemma.

\begin{lem}\label{prop:2.4}{\it{Let $(Y,f)\in\mathrm{F} \rtimes_\zeta \mathcal{B}$. Then
$\lambda_{(Y,f)}=(f,-1_{\mathrm{F}Y})$ and $\mathrm{G}'(Y,f)=(\mathrm{F}Y,\zeta_Y-\mathrm{F}(f))$,
$\alpha_{(Y,f)}=f$ and $\beta_{(Y,f)}=\zeta_Y-\mathrm{F}(f)$. In particular, when $\zeta=0$, we have $p\mathrm{G}\cong\mathrm{F}p$.
}}
\end{lem}
\begin{proof}Since $(\mathcal{B},\mathrm{F}\rtimes_\zeta\mathcal{B},i',e',r')$ is a cleft coextension, we get an exact sequence from (2.1)
$$0 \to (Y,f) \xrightarrow{\mu_{(Y,f)}} r'e'(Y,f) \xrightarrow{\lambda_{(Y,f)}} \mathrm{G}'(Y,f) \to 0.$$
By the adjunction isomorphism
$\operatorname{Hom}_{\mathrm{F}\rtimes_\zeta\mathcal{B}}((Y,f),r'(Y))\cong
\operatorname{Hom}_{\mathcal{B}}(Y,Y)$, we can calculate that $\mu_{(Y,f)}=\left(\begin{smallmatrix}1_Y\\f\end{smallmatrix}\right)$.
Consider the following commutative diagram with exact rows
$$
\xymatrix@C=4em@R=3em{
0 \ar[r] & Y \ar[r]^{\left(\begin{smallmatrix}1_Y \\ f\end{smallmatrix}\right)\quad\quad} \ar[d]^{f} & Y\oplus \mathrm{F}Y \ar[r]^{\quad(f , -1_{\mathrm{F}Y})} \ar[d]^{\left(\begin{smallmatrix}0 & 1_{\mathrm{F}Y} \\ 0 & \zeta_Y \end{smallmatrix}\right)} & \mathrm{F}Y \ar[r] \ar[d]^{\zeta_{Y}-\mathrm{F}(f)} & 0 \\
0 \ar[r] & \mathrm{F}Y \ar[r]^{\left(\begin{smallmatrix}1_{\mathrm{F}Y} \\ \mathrm{F}(f)\end{smallmatrix}\right)\quad\quad} & \mathrm{F}Y\oplus \mathrm{F}^{2}Y \ar[r]^{\quad(\mathrm{F}(f), -1_{\mathrm{F}^{2}Y})} & \mathrm{F}^{2}Y \ar[r] & 0.
}
$$
Further, consider the following diagram
$$
\xymatrix{
\mathrm{F}Y \ar[r]^{\zeta_Y-\mathrm{F}(f)} \ar[d]_{\zeta_Y-\mathrm{F}(f)} & \mathrm{F}^{2}Y \ar[d]^{\zeta_{\mathrm{F}Y}} \\
\mathrm{F}^{2}Y \ar[r]_{\mathrm{F}(\zeta_Y-\mathrm{F}(f))} & \mathrm{F}^{3}Y.
}$$
Since $\zeta$ is a natural transformation, we have $\mathrm{F}^2(f)\zeta_Y=\zeta_{\mathrm{F}Y}\mathrm{F}(f)$.
Since $\zeta$ is coassociative, we have $\mathrm{F}(\zeta_Y)\zeta_Y=\zeta_{\mathrm{F}Y}\zeta_Y$. Then
$$
\zeta_{\mathrm{F}Y}(\zeta_Y-\mathrm{F}(f))
=\zeta_{\mathrm{F}Y}\zeta_Y-\zeta_{\mathrm{F}Y}\mathrm{F}(f)
=\mathrm{F}(\zeta_Y)\zeta_Y-\mathrm{F}^2(f)\zeta_Y.
$$
Since $(Y,f)\in\mathrm{F}\rtimes_{\zeta}\mathcal{B}$, we have $\mathrm{F}(f)f=\zeta_{Y}f$.
Hence $\mathrm{F}^2(f)\mathrm{F}(f)=\mathrm{F}(\zeta_{Y})\mathrm{F}(f)$. Then
$$
\aligned
\mathrm{F}(\zeta_{Y}-\mathrm{F}(f))(\zeta_{Y}-\mathrm{F}(f))
&=(\mathrm{F}(\zeta_{Y})-\mathrm{F}^2(f))\zeta_{Y}-(\mathrm{F}(\zeta_{Y})-\mathrm{F}^2(f))\mathrm{F}(f) \\
&=\mathrm{F}(\zeta_{Y})\zeta_{Y}-\mathrm{F}^2(f)\zeta_{Y}-\mathrm{F}(\zeta_{Y})\mathrm{F}(f)+\mathrm{F}
^2(f)\mathrm{F}(f) \\
&=\mathrm{F}(\zeta_{Y})\zeta_{Y}-\mathrm{F}^2(f)\zeta_{Y}.
\endaligned
$$
Thus $\zeta_{\mathrm{F}Y}(\zeta_{Y}-\mathrm{F}(f))=\mathrm{F}(\zeta_{Y}-\mathrm{F}f)(\zeta_{Y}-
\mathrm{F}(f))$. Consequently, $(\mathrm{F}Y,
\zeta_{Y}-\mathrm{F}(f))\in\mathrm{F}\rtimes_{\zeta}\mathcal{B}$.
We obtain an exact sequence
$$
0 \to (Y,f) \xrightarrow{\bigl(\begin{smallmatrix}1_Y \\ f\end{smallmatrix}\bigr)} (Y\oplus\mathrm{F}Y,\bigl(\begin{smallmatrix}0 & 1_{\mathrm{F}Y} \\ 0 & \zeta_Y \end{smallmatrix}\bigr)) \xrightarrow{(f,-1_{\mathrm{F}Y})} (\mathrm{F}Y,\zeta_Y-\mathrm{F}(f)) \to 0
$$
in $\mathrm{F}\rtimes_{\zeta}\mathcal{B}$.
By Lemma 2.3 (4), we have $\lambda_{(Y,f)}=(f,-1_{\mathrm{F}Y})$ and $\mathrm{G}'(Y,f)=(\mathrm{F}Y,\zeta_Y-\mathrm{F}(f))$.
Continuing this process, we obtain
$$
\mu_{\mathrm{G'}(Y,f)}=\left(\begin{smallmatrix}1_{\mathrm{F}Y} \\ \zeta_{Y}-\mathrm{F}(f)\end{smallmatrix}\right),\quad \lambda_{\mathrm{G'}(Y,f)}=(\zeta_{Y}-\mathrm{F}(f),-1_{\mathrm{F}^{2}Y}),
$$
$$
\mathrm{G'}^2(Y,f)=(\mathrm{F}^{2}Y,\zeta_{\mathrm{F}Y}-\mathrm{F}(\zeta_Y-\mathrm{F}(f))),\quad \mu_{\mathrm{G'}^2(Y,f)}=\left(\begin{smallmatrix}1_{\mathrm{F}^{2}Y} \\ \zeta_{\mathrm{F}Y}-\mathrm{F}(\zeta_Y-\mathrm{F}(f))\end{smallmatrix}\right).
$$
Consider the following exact sequence
$$
\xymatrix{
r'e'(Y,f) \ar[rr]^{\widetilde{\alpha}_{(Y,f)}} \ar@{->>}[rd]_{\lambda_{(Y,f)}} & & r'e'\mathrm{G'}(Y,f) \ar[rr]^{\widetilde{\beta}_{(Y,f)}} \ar@{->>}[rd]_{\lambda_{\mathrm{G'}(Y,f)}} & & r'e'\mathrm{G'}^2(Y,f) \ar[r]  & \cdots,\\
& \mathrm{G'}(Y,f) \ar@{^(->}[ru]^{\mu_{\mathrm{G'}(Y,f)}} & & \mathrm{G'}^2(Y,f) \ar@{^(->}[ru]^{\mu_{\mathrm{G'}^2(Y,f)}} & &
}
$$
Then
$$
\widetilde{\alpha}_{(Y,f)}=\mu_{\mathrm{G'}(Y,f)}\lambda_{(Y,f)}
=\left(\begin{smallmatrix}f & -1_{\mathrm{F}Y} \\ 0 & \mathrm{F}(f)-\zeta_Y\end{smallmatrix}\right),
$$
$$
\widetilde{\beta}_{(Y,f)}=\mu_{\mathrm{G'}^2(Y,f)}\lambda_{\mathrm{G'}(Y,f)}
=\left(\begin{smallmatrix}\zeta_{Y}-\mathrm{F}(f) & -1_{\mathrm{F}^{2}Y} \\ 0 & \mathrm{F}(\zeta_Y-\mathrm{F}(f))-\zeta_{\mathrm{F}Y}\end{smallmatrix}\right).
$$
We have the following exact sequence
$$
(Y\oplus\mathrm{F}Y, \left(\begin{smallmatrix}0 & 1_{\mathrm{F}Y} \\ 0 & \zeta_Y\end{smallmatrix}\right)) \xrightarrow{\widetilde{\alpha}_{(Y,f)}}
(\mathrm{F}Y\oplus\mathrm{F}^2Y, \left(\begin{smallmatrix}0 & 1_{\mathrm{F}^2Y} \\ 0 & \zeta_{\mathrm{F}Y}\end{smallmatrix}\right))
\xrightarrow{\widetilde{\beta}_{(Y,f)}}
(\mathrm{F}^2Y\oplus\mathrm{F}^3Y, \left(\begin{smallmatrix}0 & 1_{\mathrm{F}^3Y} \\ 0 & \zeta_{\mathrm{F}^2Y}\end{smallmatrix}\right)).
$$
Now, consider the following commutative diagram with exact columns
$$
\xymatrix@C=4em@R=1.6em{
Y \ar[rr]^{f} \ar[dd]_{\left(\begin{smallmatrix}1_Y\\0\end{smallmatrix}\right)} && \mathrm{F}Y \ar[rr]^{\zeta_Y-\mathrm{F}(f)} \ar[dd]_{\left(\begin{smallmatrix}1_{\mathrm{F}Y}\\0\end{smallmatrix}\right)} && \mathrm{F}^{2}Y \ar[dd]^{\left(\begin{smallmatrix}1_{\mathrm{F}^{2}Y}\\0\end{smallmatrix}\right)} \\
&&&& \\
Y\oplus \mathrm{F}Y \ar[rr]^{\left(\begin{smallmatrix}f & -1_{\mathrm{F}Y} \\ 0 & \mathrm{F}(f)-\zeta_Y\end{smallmatrix}\right)} \ar[dd]_{\left(\begin{smallmatrix}0 & 1_{\mathrm{F}Y} \\ 0 & \zeta_Y\end{smallmatrix}\right)}
&& \mathrm{F}Y\oplus \mathrm{F}^{2}Y \ar[rr]^{\left(\begin{smallmatrix}\zeta_{Y}-\mathrm{F}(f) & -1_{\mathrm{F}^{2}Y} \\ 0 & \mathrm{F}(\zeta_Y-\mathrm{F}(f))-\zeta_{\mathrm{F}Y}\end{smallmatrix}
\right)} \ar[dd]_{\left(\begin{smallmatrix}0 & 1_{\mathrm{F}^{2}Y} \\ 0 & \zeta_{\mathrm{F}Y}\end{smallmatrix}\right)} && \mathrm{F}^{2}Y\oplus \mathrm{F}^{3}Y \ar[dd]^{\left(\begin{smallmatrix}0 & 1_{\mathrm{F}^{3}Y} \\ 0 & \zeta_{\mathrm{F}^{2}Y}\end{smallmatrix}\right)} \\
&&&& \\
\mathrm{F}Y\oplus \mathrm{F}^{2}Y \ar[rr]^{\left(\begin{smallmatrix}\mathrm{F}(f) & -1_{\mathrm{F}^{2}Y} \\ 0 & \mathrm{F}(\mathrm{F}(f)-\zeta_Y)\end{smallmatrix}\right)}
&& \mathrm{F}^{2}Y\oplus \mathrm{F}^{3}Y \ar[rr]^{\left(\begin{smallmatrix}\mathrm{F}(\zeta_{Y}-\mathrm{F}(f)) &-1_{\mathrm{F}^{3}Y} \\ 0 & \mathrm{F}(\mathrm{F}(\zeta_Y-\mathrm{F}(f))-\zeta_{\mathrm{F}Y})\end{smallmatrix}\right)} && \mathrm{F}^{3}Y\oplus\mathrm{F}^{4}Y.
 }
$$
Note that $\alpha_{(Y,f)}=f$ and $\beta_{(Y,f)}=\zeta_Y-\mathrm{F}(f)$. In particular, when $\zeta=0$, we immediately have $\beta_{(Y,f)}=-\mathrm{F}(\alpha_{(Y,f)})$. Then
$$
p'\mathrm{G'}(Y,f)\cong\mathrm{Ker}\beta_{(Y,f)}=\mathrm{Ker}(-\mathrm{F}(\alpha_{(Y,f)}))\cong \mathrm{F}(\mathrm{Ker}\alpha_{(Y,f)})=\mathrm{F}(p'(Y,f)).
$$
Thus $p'\mathrm{G'}\cong\mathrm{F}p'$.
For any $X\in\mathcal{A}$, we have $\Omega(X)\in\mathrm{F}\rtimes_\zeta\mathcal{B}$.
Since $p\Omega^{-1}\cong p'$ and $\Omega\mathrm{G}\Omega^{-1}\cong\mathrm{G}'$, we have
$p\mathrm{G}(X)\cong p\Omega^{-1}\Omega\mathrm{G}\Omega^{-1}(\Omega(X))
\cong\mathrm{F}p\Omega^{-1}(\Omega(X))\cong\mathrm{F}p(X)$.
Hence $p\mathrm{G}\cong\mathrm{F}p$.
\end{proof}

Next, we present a main result of this paper.

\begin{thm}\label{prop:2.4}{\it{
Let $(\mathcal{B},\mathcal{A},i,e,r)$ be cocompatible and $X\in \mathcal{A}$. Consider the following conditions:

$(1)$ $X \in \mathcal{GI}(\mathcal{A})$.

$(2)$ $p(X) \in \mathcal{GI}(\mathcal{B})$ and $p(\lambda_X)$ is an epimorphism.

$(3)$ $p(X) \in \mathcal{GI}(\mathcal{B})$ and there exists an exact sequence
$$
e(X) \xrightarrow{\alpha_X} \mathrm{F}e(X) \xrightarrow{\beta_X} \mathrm{F}^2 e(X).
$$
Then $(1)\Rightarrow(2)\Leftrightarrow(3)$. In particular, when the natural transformation $\zeta:\mathrm{F}\to \mathrm{F}^2$ is zero, we have $(3)\Rightarrow(1)$.
}}
\end{thm}
\begin{proof} $(1)\Rightarrow(2)$ Let $X \in \mathcal{GI}(\mathcal{A})$. Then there exists a complete $\mathcal{A}$-injective resolution $(K,\delta)$ such that $X \cong \mathrm{Im}\delta^0$. Since $(\mathcal{B},\mathcal{A},i,e,r)$ is cocompatible, it follows from Remark 4.5 that $p(X) \in \mathcal{GI}(\mathcal{B})$. Since $K^l \in \mathrm{\mathcal{I}}(\mathcal{A})$, we obtain the following exact sequence from (2.1)
$$
0 \to K^l \xrightarrow{\mu_{K^l}} re(K^l) \xrightarrow{\lambda_{K^l}} \mathrm{G}(K^l) \to 0.
$$
Clearly, the above exact sequence splits, and hence $p(\lambda_{K^l})$ is an epimorphism.
That is, there is an exact sequence
$$
0 \to p(K^l)\xrightarrow{} pre(K^l) \xrightarrow{p(\lambda_{K^l})} p\mathrm{G}(K^l) \to 0.
$$
Thus there is an exact sequence of complexes
$$
0 \to p(K) \xrightarrow{} pre(K) \xrightarrow{} p\mathrm{G}(K) \to 0.
$$
Since $e$ is exact and $pr \cong \mathrm{Id}_{\mathcal{B}}$, we get that $pre(K) \cong e(K)$ is exact. Moreover, since $(\mathcal{B},\mathcal{A},i,e,r)$ is cocompatible, we obtain that $p(K)$ is exact. Then $p\mathrm{G}(K)$ is exact.
Now, consider the complete $\mathcal{A}$-injective resolution $K$.
Let $\pi: K^0 \to X$ be the epimorphism and $\varepsilon:X\rightarrow K^1$ be the inclusion such that $\delta^0=\varepsilon\pi$.
Since $p$ and $\mathrm{G}$ are left exact, we get that $p\mathrm{G}$ is also left exact.
Then we obtain that $p\mathrm{G}(\pi)$ is an epimorphism. Consider the following commutative diagram
$$
\xymatrix{
pre(K^0) \ar[r]^{pre(\pi)} \ar[d]_{p(\lambda_{K^0})}
& pre(X)\ar[d]^{p(\lambda_X)} \\
p\mathrm{G}(K^0) \ar[r]^{p\mathrm{G}(\pi)}
& p\mathrm{G}(X).
}
$$
Namely, $p(\lambda_X)pre(\pi) = p\mathrm{G}(\pi)p(\lambda_{K^0})$. Since both $p(\lambda_{K^0})$ and $p\mathrm{G}(\pi)$ are epimorphisms, we have that $p(\lambda_X)$ is an epimorphism.

$(2)\Rightarrow(3)$ Assume that $p(\lambda_X)$ is an epimorphism. Since $p(\mu_{\mathrm{G}^2(X)})$ is a monomorphism, and there exists the following exact sequence
$$
0 \to p\mathrm{G}(X) \xrightarrow{p(\mu_{\mathrm{G}(X)})} \mathrm{F}e(X) \xrightarrow{p(\lambda_{\mathrm{G}(X)})} p\mathrm{G}^2(X),
$$
we can have $\mathrm{Ker}\beta_X =\mathrm{Ker} p(\mu_{\mathrm{G}^2(X)})p(\lambda_{\mathrm{G}(X)})=\mathrm{Ker}p(\lambda_{\mathrm{G}(X)})=\mathrm{Im} p(\mu_{\mathrm{G}(X)})$. Moreover, since $p(\lambda_X)$ is an epimorphism, we can get $\mathrm{Im} \alpha_X =\mathrm{Im}p(\mu_{\mathrm{G}(X)})p(\lambda_X)=\mathrm{Im} p(\mu_{\mathrm{G}(X)})$. Then there exists an exact sequence
$$
e(X) \xrightarrow{\alpha_X} \mathrm{F}e(X) \xrightarrow{\beta_X} \mathrm{F}^2 e(X).
$$

$(3)\Rightarrow(2)$ Consider the exact sequence
$$
e(X) \xrightarrow{\alpha_X} \mathrm{F}e(X) \xrightarrow{\beta_X} \mathrm{F}^2 e(X).
$$
Then $\mathrm{Im}\alpha_X =\mathrm{Ker}\beta_X=\mathrm{Ker}p(\mu_{\mathrm{G}^2(X)}) p(\lambda_{\mathrm{G}(X)})$. Since $p(\mu_{\mathrm{G}^2(X)})$ is a monomorphism, we have $\ker \beta_X=\ker p(\lambda_{\mathrm{G}(X)})$. Consider the following exact sequence
$$
0 \to p\mathrm{G}(X) \xrightarrow{p(\mu_{\mathrm{G}(X)})} \mathrm{F}e(X) \xrightarrow{p(\lambda_{\mathrm{G}(X)})} p\mathrm{G}^2(X).
$$
Then $\mathrm{Im}p(\mu_{\mathrm{G}(X)})=\mathrm{Ker}p(\lambda_{\mathrm{G}(X)})$, and hence $\mathrm{Im}\alpha_{X}=\mathrm{Im}p(\mu_{\mathrm{G}(X)})$. Obviously, $$p(\mu_{\mathrm{G}(X)})\colon p\mathrm{G}(X) \to\mathrm{Im}p(\mu_{\mathrm{G}(X)})$$
is an isomorphism. Consider the following commutative diagram
$$
\xymatrix{
e(X) \ar[r]^{\alpha_X} \ar[d]^{p(\lambda_X)}
& \mathrm{Im}\alpha_X \ar[r]  \ar@{=}[d] & 0 \\
p\mathrm{G}(X) \ar[r]^{p(\mu_{\mathrm{G}(X)})\quad}
& \mathrm{Im}p(\mu_{\mathrm{G}(X)}) \ar[r] & 0.
}
$$
Then $p(\lambda_X)=(p(\mu_{\mathrm{G}(X)}))^{-1}\alpha_X$, and hence $p(\lambda_X)$ is an epimorphism.

$(3)\Rightarrow(1)$ Assume that $\zeta=0$, $p(X)\in\mathcal{GI}(\mathcal{B})$ and there exists an exact sequence
$$
e(X) \xrightarrow{\alpha_X}\mathrm{F}e(X) \xrightarrow{\beta_X} \mathrm{F}^2 e(X).
$$
By the equivalence of categories $\Omega$, $\Omega(X)=(e(X),\nu_{e(X)}e(\mu_X))$. For simplicity, write $f_X=\nu_{e(X)}e(\mu_X)$. That is, $\Omega(X)=(e(X),f_X)$. By Lemma 6.1, we can obtain $\alpha_{\Omega(X)}=f_X$ and $\beta_{\Omega(X)}=-\mathrm{F}(f_X)$.
Then we have the following complex
$$e'(e(X),f_X)\xrightarrow{f_X}\mathrm{F}e'(e(X),f_X)\xrightarrow{-\mathrm{F}(f_X)}\mathrm{F}^{2}
e'(e(X),f_X).$$
By the equivalence of categories $\Omega$, the above complex is exact.
Then we have  the exact sequence $e(X)\xrightarrow{f_X}\mathrm{F}e(X)\xrightarrow{\mathrm{F}(f_X)}\mathrm{F}^{2}e(X)$,
and hence there exists a short exact sequence
$$0\rightarrow\mathrm{Ker}f_{X}\xrightarrow{\delta}e(X)\xrightarrow{\iota}\mathrm{F}(\mathrm{Ker}f_{X}) \rightarrow0.$$
Note that $f_X=\mathrm{F}(\delta)\iota$. Let $J$ be a complete $\mathcal{B}$-injective resolution such that $p(X)\cong\mathrm{Im}d^0$. Since $p\cong p'\Omega$, we have
$$p(X)\cong p'\Omega(X)=p'(e(X),f_X)=\mathrm{Ker}f_{X}.$$
Thus $\mathrm{Ker}f_{X}\cong\mathrm{Im}d^0$. Since $(\mathcal{B},\mathcal{A},i,e,r)$ is a cocompatible cleft coextension, we know that $\mathrm{F}(J)$ and $\mathrm{Hom}_{\mathcal{B}}(\mathrm{F}(I),J)$ are exact for any $I\in \mathcal{I}(\mathcal{B})$. Hence $\mathrm{Ext}^1_{\mathcal{B}}(\mathrm{F}(J^k),
\mathrm{Im}d^k)=0$. Let $\pi:J^0\rightarrow\mathrm{Ker}f_{X}$ be the epimorphism and $\varepsilon:\mathrm{Ker}f_{X}\rightarrow J^1$ be the inclusion such that $d^0=\varepsilon\pi$. Then there exists a morphism $\varphi\colon\mathrm{F}(J^0)\rightarrow e(X)$ such that $\iota\varphi=\mathrm{F}(\pi)$. Moreover, since $J^{1}$ is injective, there exists a morphism $\psi\colon e(X)\rightarrow J^1$ such that $\psi\delta=\varepsilon$. Applying the generalized horseshoe lemma to the above exact sequence, we obtain the following commutative diagrams with exact rows and columns:
$$
\small\xymatrix@R=0.8cm@C=0.5cm{
&\vdots \ar[d]_{}  &\vdots \ar[d]_{}  &\vdots \ar[d]_{}  &  \\
0 \ar[r]^{}  &J^{-1} \ar[d]_{d^{-1}} \ar[r]^{\left(\begin{smallmatrix}1\\0\end{smallmatrix}\right)\quad\quad} &J^{-1}\oplus \mathrm{F}(J^{-1})  \ar[d]_{\gamma^{-1}} \ar[r]^{\quad(0,1)} &\mathrm{F}(J^{-1}) \ar[d]_{\mathrm{F}(d^{-1})} \ar[r]^{} &0   \\
0 \ar[r]^{}   &J^{0} \ar[d]_{\pi} \ar[r]^{\left(\begin{smallmatrix}1\\0\end{smallmatrix}\right)\quad\quad} & J^{0} \oplus  \mathrm{F}(J^{0})\ar[d]_{(\delta\pi,\varphi)} \ar[r]^{\quad(0,1)} &\mathrm{F}(J^{0}) \ar[d]_{\mathrm{F}(\pi)} \ar[r]^{} &0   \\
   0 \ar[r]^{}   &\mathrm{Ker}f_{X} \ar[d]_{} \ar[r]^{\delta}  &e(X) \ar[d]_{} \ar[r]^{\iota}  &\mathrm{F}(\mathrm{Ker}f_{X}) \ar[d]_{} \ar[r]^{}  &0  \\
                 &0                 &0                 &0                 &
}
$$
and
$$
\small\xymatrix@R=0.8cm@C=0.5cm{
                 &0 \ar[d]_{}  &0 \ar[d]_{}  &0 \ar[d]_{}  &\\
   0 \ar[r]^{}   &\mathrm{Ker}f_{X} \ar[d]_{\varepsilon} \ar[r]^{\delta}  &e(X) \ar[d]_{\left(\begin{smallmatrix}\psi\\ \mathrm{F}(\varepsilon)\iota\end{smallmatrix}\right)} \ar[r]^{\iota}  &\mathrm{F}(\mathrm{Ker}f_{X}) \ar[d]_{\mathrm{F}(\varepsilon)} \ar[r]^{}  &0\\
   0 \ar[r]^{}   &J^1 \ar[d]_{d^1} \ar[r]^{\left(\begin{smallmatrix}1\\0\end{smallmatrix}\right)\quad\quad} & J^1 \oplus \mathrm{F}(J^1)\ar[d]_{\gamma^1} \ar[r]^{\quad(0,1)} &\mathrm{F}(J^1) \ar[d]_{\mathrm{F}(d^1)} \ar[r]^{} &0\\
   0 \ar[r]^{}   &J^2 \ar[d]_{} \ar[r]^{\left(\begin{smallmatrix}1\\0\end{smallmatrix}\right)\quad\quad} & J^2\oplus \mathrm{F}(J^2) \ar[d]_{} \ar[r]^{\quad(0,1)} &\mathrm{F}(J^2) \ar[d]_{} \ar[r]^{} &0\\
                 &\vdots        &\vdots        &\vdots        &  \\
}
$$
where $\gamma^k=\left(\begin{smallmatrix}d^k&\sigma^k\\0&\mathrm{F}(d^k)\end{smallmatrix}\right)$ and $\sigma^k:\mathrm{F}(J^k)\rightarrow J^{k+1}$.
So $\gamma^{0}=\left(\begin{smallmatrix}\psi\\\mathrm{F}(\varepsilon)\iota\end{smallmatrix}\right)
(\delta\pi,\varphi)=\left(\begin{smallmatrix}d^0&\psi\varphi\\0&\mathrm{F}(d^0)\end{smallmatrix}\right)$. Then we obtain an exact sequence
$$
\cdots \xrightarrow{\gamma^{-2}} J^{-1}\oplus\mathrm{F}(J^{-1})\xrightarrow{\gamma^{-1}} J^{0}\oplus\mathrm{F}(J^{0})\xrightarrow{\gamma^{0}}J^{1}\oplus\mathrm{F}(J^{1})\xrightarrow{\gamma^{1}} \cdots,$$
where $e(X)=\mathrm{Im}\gamma^{0}$. Consider the following diagrams whose first row is exact
$$
\xymatrix{
\cdots \ar[r] & J^{-1}\oplus \mathrm{F}(J^{-1})\ar[r]^{\gamma^{-1}}\ar[d]^{\left(\begin{smallmatrix}0&1_{\mathrm{F}(J^{-1})}\\0&0
\end{smallmatrix}\right)}
&J^0\oplus\mathrm{F}(J^0)\ar[r]^{\quad(\delta\pi,\varphi)}\ar[d]^{\left(\begin{smallmatrix}0&1
_{\mathrm{F}(J^0)}\\0&0\end{smallmatrix}\right)}
&e(X)\ar[r]\ar[d]^{f_X}&0\\\cdots \ar[r] &\mathrm{F}(J^{-1})\oplus \mathrm{F}^2(J^{-1})\ar[r]^{\quad\mathrm{F}(\gamma^{-1})}
&\mathrm{F}(J^0)\oplus \mathrm{F}^2(J^0)\ar[r]^{\quad \mathrm{F}(\delta\pi,\varphi)}&\mathrm{F}(e(X))\ar[r]&0
}
$$
and
$$
\xymatrix{
0\ar[r]& e(X)\ar[r]^{\left(\begin{smallmatrix}\psi\\\mathrm{F}(\varepsilon)\iota\end{smallmatrix}\right)\qquad}\ar[d]^{f_X}
&J^1\oplus \mathrm{F}(J^1)\ar[r]^{\gamma^1}\ar[d]^{\left(\begin{smallmatrix}0&1_{\mathrm{F}(J^1)}\\0&0\end{smallmatrix}\right)}
&J^2\oplus\mathrm{F}(J^2)\ar[r]\ar[d]^{\left(\begin{smallmatrix}0&1_{\mathrm{F}(J^2)}\\0&0\end{smallmatrix}\right)}
&\cdots\\0\ar[r]&\mathrm{F}(e(X))\ar[r]^{\mathrm{F}\left(\begin{smallmatrix}\psi\\\mathrm{F}(\varepsilon)\iota\end{smallmatrix}\right)\quad}
&\mathrm{F}(J^1)\oplus\mathrm{F}^2(J^1)\ar[r]^{\mathrm{F}(\gamma^1)}&\mathrm{F}(J^2)\oplus \mathrm{F}^2(J^2)\ar[r]&\cdots.
}
$$
$\mathrm{F}(\delta\pi,\varphi)\left(\begin{smallmatrix}0&1_{\mathrm{F}(J^0)}\\0&0
\end{smallmatrix}\right)=(0,\mathrm{F}(\delta)\mathrm{F}(\pi))=(0,\mathrm{F}(\delta)\iota\varphi)$. Since $f_X=\mathrm{F}(\delta)\iota$, we have
$$
f_X(\delta\pi,\varphi)=(\mathrm{F}(\delta)\iota\delta\pi,\mathrm{F}(\delta)\iota\varphi)=
(0,\mathrm{F}(\delta)\iota\varphi).
$$
Moreover,
$$\mathrm{F}\left(\begin{smallmatrix}\psi\\ \mathrm{F}(\varepsilon)\iota\end{smallmatrix}\right)f_X
=\left(\begin{smallmatrix}\mathrm{F}(\psi)f_X \\ \mathrm{F}^2(\varepsilon)\mathrm{F}(\iota)
f_X\end{smallmatrix}\right)=\left(\begin{smallmatrix}\mathrm{F}(\psi\delta)\iota \\ \mathrm{F}^2(\varepsilon)\mathrm{F}(\iota\delta)\iota\end{smallmatrix}\right)
=\left(\begin{smallmatrix}\mathrm{F}(\varepsilon)\iota\\ 0\end{smallmatrix}\right)
$$
and $\left(\begin{smallmatrix}0&1_{\mathrm{F}(J^1)}\\0&0\end{smallmatrix}\right)\left(
\begin{smallmatrix}\psi\\\mathrm{F}(\varepsilon)\iota\end{smallmatrix}\right)=
\left(\begin{smallmatrix}\mathrm{F}(\varepsilon)\iota\\0 \end{smallmatrix}\right)$.
For any integer $k\neq 0$,
$$\mathrm{F}(\gamma^{k})\left(\begin{smallmatrix} 0 & 1_{\mathrm{F}(J^k)} \\ 0 & 0 \end{smallmatrix}\right)=\left(\begin{smallmatrix} \mathrm{F}(d^k) & \mathrm{F}(\sigma^k) \\ 0 & \mathrm{F}^2(d^k) \end{smallmatrix}\right)\left(\begin{smallmatrix} 0 & 1_{\mathrm{F}(J^k)} \\ 0 & 0 \end{smallmatrix}\right)=\left(\begin{smallmatrix} 0 & \mathrm{F}(d^k) \\ 0 & 0\end{smallmatrix}\right),$$
$$\left(\begin{smallmatrix} 0 & 1_{\mathrm{F}(J^{k+1})} \\ 0 & 0 \end{smallmatrix}\right)\gamma^{k}=\left(\begin{smallmatrix} 0 & 1_{\mathrm{F}(J^{k+1})} \\ 0 & 0 \end{smallmatrix}\right)\left(\begin{smallmatrix} d^k & \sigma^k \\ 0 & \mathrm{F}(d^k) \end{smallmatrix}\right)=\left(\begin{smallmatrix} 0 & \mathrm{F}(d^k) \\ 0 & 0\end{smallmatrix}\right).$$
Thus the above diagrams are commutative.
Since $r'$ preserves injective objects, we get an exact sequence of injective objects
$$\Gamma: \cdots \xrightarrow{\gamma^{-2}} r'(J^{-1})\xrightarrow{\gamma^{-1}} r'(J^0)\xrightarrow{\gamma^0}r'(J^1)\xrightarrow{\gamma^1} \cdots$$
in $\mathrm{F}\rtimes\mathcal{B}$ with $(e(X),f_X)=\mathrm{Im}\gamma^0$. Consider the following commutative diagram
$$
\xymatrix@C=2.5em@R=1.8em{
\cdots \ar[r]^{d^{-2}\quad\quad} &
J^{-1} \ar[r]^{d^{-1}} \ar[d]_{\left(\begin{smallmatrix}1\\0\end{smallmatrix}\right)} &
J^{0} \ar[r]^{d^{0}} \ar[d]_{\left(\begin{smallmatrix}1\\0\end{smallmatrix}\right)} &
J^{1} \ar[r]^{d^{1}} \ar[d]_{\left(\begin{smallmatrix}1\\0\end{smallmatrix}\right)} &
\cdots
\\
\cdots \ar[r]^{\gamma^{-2}\quad\quad} &
J^{-1}\oplus \mathrm{F}(J^{-1}) \ar[r]^{\gamma^{-1}} \ar[d]_{\left(\begin{smallmatrix}0&1\\0&0\end{smallmatrix}\right)} &
J^{0}\oplus \mathrm{F}(J^{0}) \ar[r]^{\gamma^{0}} \ar[d]_{\left(\begin{smallmatrix}0&1\\0&0\end{smallmatrix}\right)} &
J^{1}\oplus \mathrm{F}(J^{1}) \ar[r]^{\quad\gamma^{1}} \ar[d]_{\left(\begin{smallmatrix}0&1\\0&0\end{smallmatrix}\right)} &
\cdots
\\
\cdots \ar[r]^{\mathrm{F}(\gamma^{-2})\quad\quad\quad} &
\mathrm{F}(J^{-1})\oplus \mathrm{F}^2(J^{-1}) \ar[r]^{\mathrm{F}(\gamma^{-1})} &
\mathrm{F}(J^{0})\oplus \mathrm{F}^2(J^{0}) \ar[r]^{\mathrm{F}(\gamma^{0})} &
\mathrm{F}(J^{1})\oplus \mathrm{F}^2(J^{1}) \ar[r]^{\quad\quad\mathrm{F}(\gamma^{1})} &
\cdots.
}
$$
Then we have $p'(\Gamma)=J$. Let $L\in\mathcal{I}(\mathrm{F}\rtimes\mathcal{B})$. By \cite[Lemma 2.6]{PK-2026}, $L$ is a direct summand of $r'(E)$ for some $E \in \mathcal{I}(\mathcal{B})$. To show that $\Gamma$ is a complete $\mathrm{F}\rtimes\mathcal{B}$-injective resolution, it suffices to prove that $\mathrm{Hom}_{\mathrm{F}\rtimes\mathcal{B}}(r'(E),\Gamma)$ is exact. We have the following exact sequence from (2.1)
$$0\rightarrow i'(E)\rightarrow r'e'i'(E)\rightarrow\mathrm{G'}i'(E)\rightarrow 0.$$
Since $e'i'\cong\mathrm{Id}_{\mathcal{B}}$, we have $r'e'i'(E)\cong r'(E)$.
By Remark 3.1 and Lemma 6.1, we obtain
$\mathrm{G'}i'(E)=\mathrm{G'}(E,0)
=(\mathrm{F}(E),0)=i'\mathrm{F}(E)$. This yields the following exact sequence
$$0\rightarrow i'(E)\rightarrow r'(E)\rightarrow i'\mathrm{F}(E)\rightarrow 0.$$
So we obtain a short exact sequence of complexes
$$0\rightarrow\mathrm{Hom}_{\mathrm{F}\rtimes\mathcal{B}}(i'\mathrm{F}(E),\Gamma)\rightarrow
\mathrm{Hom}_{\mathrm{F}\rtimes\mathcal{B}}(r'(E),
\Gamma)\rightarrow\mathrm{Hom}_{\mathrm{F}\rtimes\mathcal{B}}(i'(E),\Gamma)\rightarrow0.$$
Note that $\mathrm{Hom}_{\mathrm{F}\rtimes\mathcal{B}}(i'\mathrm{F}(E),\Gamma)\cong \mathrm{Hom}_{\mathcal{B}}(\mathrm{F}(E),p'(\Gamma))=\mathrm{Hom}_{\mathcal{B}}(\mathrm{F}(E),J)$ is exact, and $\mathrm{Hom}_{\mathrm{F}\rtimes\mathcal{B}}\\
(i'(E),\Gamma)\cong\mathrm{Hom}_{\mathcal{B}}(E,p'(\Gamma))=\mathrm{Hom}_{\mathcal{B}}(E,J)$ is exact. Therefore, $\mathrm{Hom}_{\mathrm{F}\rtimes\mathcal{B}}(r'(E),\Gamma)$ is exact. Then $\Gamma$ is a complete $\mathcal{\mathrm{F}\rtimes\mathcal{B}}$-injective resolution, and hence $(e(X),f_X)\in\mathcal{GI}(\mathcal{\mathrm{F}\rtimes\mathcal{B}})$. So we have $X\cong\Omega^{-1}\Omega(X)=\Omega^{-1}(e(X),f_X)\in\mathcal{GI}(\mathcal{A})$.
\end{proof}

We are also interested in the nilpotency of functors in the paper. It is worth noting that the nilpotency of $\mathrm{F}$ may yield a special case of Theorem 6.2.

\begin{rem}\label{prop:2.4}{\it{Let $(\mathcal{B},\mathcal{A},i,e,r)$ be cocompatible. If $\mathrm{F}^2=0$, then $\zeta=0$. Hence, by Theorem 6.2, an object $X\in \mathcal{A}$ is Gorenstein injective if and only if $p(X)$ is Gorenstein injective in $\mathcal{B}$ and $\alpha_X:e(X)\to\mathrm{F}e(X)$ is an epimorphism.
}}
\end{rem}

\section{Applications to ring-theoretic settings}
In this section, we apply Theorem 6.2 to study Gorenstein injective modules over several classes of rings. These applications illustrate how cocompatible cleft coextensions provide a unified framework for studying Gorenstein injectivity and how the general criterion established in Theorem 6.2 takes concrete forms in different ring-theoretic settings. We also give a counterexample showing that the assumption $\zeta=0$ in the implication $(3) \Rightarrow (1)$ of Theorem 6.2 cannot be omitted in general.

\vskip.2cm
{\bf 7.1. Applications to $\theta$-extension rings and matrix rings}

In this subsection, we apply Theorem 6.2 to investigate Gorenstein injective modules over four classes of rings. We first establish a necessary condition for Gorenstein injectivity over $\theta$-extension rings and show that it is also sufficient for trivial extension rings. We then specialize this criterion to Morita rings with zero bimodule homomorphisms. In this case, the sequence in Theorem 6.2 is exact if and only if both component sequences are exact. For formal triangular matrix rings, the associated endofunctor $\mathrm{F}$ satisfies $\mathrm{F}^2=0$, so the exactness condition reduces to the surjectivity of the structure map.

We begin by recalling the notion of a $\theta$-extension ring.

\begin{df}\label{prop:2.4}{\rm{(\cite[Definition 5.1]{NM-1993})
Let $R$ be a ring, $M$ an $R$-$R$-bimodule, and $\theta:M\otimes_R M\rightarrow M$ an $R$-$R$-bimodule homomorphism. Assume that $\theta$ is associative, that is, $\theta\circ(\theta\otimes 1_M)=\theta\circ(1_M\otimes\theta)$. The \emph{$\theta$-extension} of $R$ by $M$, denoted by $R\ltimes_\theta M$, is the ring with underlying additive group $R\oplus M$ and multiplication given by
$$
(r,m)\cdot(r',m')=(rr',rm'+mr'+\theta(m\otimes m'))
$$
for any $r$, $r'\in R$ and any $m$, $m'\in M$. In particular, if $\theta=0$, then $R\ltimes_{\theta}M$ is precisely the trivial extension ring $R\ltimes M$.
}}
\end{df}

Let $\mathrm{S}$ denote the functor $M\otimes_{R}-\colon R\text{-}\mathrm{Mod}\rightarrow R\text{-}\mathrm{Mod}$. For any $X\in R\text{-}\mathrm{Mod}$, define the homomorphism $\eta_{X}=\theta\otimes 1_{X}\colon M\otimes_{R}M\otimes_{R}X\rightarrow M\otimes_{R}X$. It is straightforward to verify that the diagram commutes
$$
\xymatrix{
M\otimes_{R}M\otimes_{R}X \ar[r]^{\quad\quad\eta_{X}} \ar[d]_{1_{M}\otimes 1_{M}\otimes\alpha}
& M\otimes_{R}X \ar[d]^{1_{M}\otimes\alpha} \\
M\otimes_{R}M\otimes_{R}Y \ar[r]^{\quad\quad\eta_{Y}}
& M\otimes_{R}Y
}
$$
whenever $\alpha\colon X\rightarrow Y$ is an $R$-homomorphism. Thus the bimodule homomorphism $\theta$ induces a natural transformation $\eta\colon\mathrm{S}^2\rightarrow\mathrm{S}$. Since $\theta$ is associative, so is $\eta$. By \cite[Proposition 5.2]{NM-1993}, $R\ltimes_\theta M\text{-}\mathrm{Mod}$ is isomorphic to the $\eta$-extension category $(R\text{-}\mathrm{Mod})\ltimes_{\eta}\mathrm{S}$ of $R\text{-}
\mathrm{Mod}$ (see \cite[Definition 1.1]{NM-1993}).
Moreover, $M\otimes_{R}-$ admits the right adjoint $\mathrm{F}=\mathrm{Hom}_{R}(M,-)$. Hence, by \cite[Proposition 4.2]{NM-1993}, there exists a coassociative natural transformation $\zeta: \mathrm{F}\rightarrow\mathrm{F}^2$ such that the category $(R\text{-}\mathrm{Mod})\ltimes_{\eta}\mathrm{S}$ is isomorphic to the category $\mathrm{F}\rtimes_{\zeta}(R\text{-}\mathrm{Mod})$. Indeed, under the canonical isomorphism $\mathrm{Hom}_R(M,\mathrm{Hom}
_R(M,X))\cong\mathrm{Hom}_R(M\otimes_{R}M,X)$, the morphism $\zeta_X\colon\mathrm{Hom}_R(M,X)
\rightarrow\mathrm{Hom}_R(M,\mathrm{Hom}_R(M,X))$ is given by $\zeta_X(\varphi)(m)(n)=\varphi(
\theta(n\otimes m))$ for any $m$, $n\in M$ and any $\varphi\in\mathrm{Hom}_R(M,X)$.

For an object $(X,f)\in(R\text{-}\mathrm{Mod})\ltimes_{\eta}\mathrm{S}$, with $X\in R\text{-}\mathrm{Mod}$ and $f:M\otimes_{R}X\rightarrow X$ its structure map, $(X,f)$ corresponds to the object $(X,f^*)\in\mathrm{F}\rtimes_{\zeta}(R\text{-}\mathrm{Mod})$ under the above isomorphism. Here, $f^*\colon X\rightarrow\mathrm{Hom}_R(M,X)$ is the adjoint morphism of $f$, defined by $f^{*}(x)(m)=f(m\otimes x)$ for any $x\in X$ and $m\in M$. Now, we will identify $R\ltimes_\theta M\text{-}\mathrm{Mod}$ with $\mathrm{F}\rtimes_{\zeta}(R\text{-}\mathrm{Mod})$.

By Section 3.1, $(R\text{-}\mathrm{Mod},\mathrm{F}\rtimes_{\zeta}(R\text{-}\mathrm{Mod})
,i,e,r)$ is a cleft coextension, where $i(X)=(X,0)$, $e(X,f^{*})=X$, $r(X)=(X\oplus \mathrm{Hom}_R(M,X),\left(\begin{smallmatrix}0 & 1_{\mathrm{Hom}_R(M,X)} \\ 0& \zeta_X \end{smallmatrix}\right))$ and $p(X,f^{*})=\mathrm{Ker}f^{*}$. Then Propositions 4.1 and 4.2 lead us to consider the following two conditions:

(C1) For any complete $R$-injective resolution $J$, and any $I\in\mathcal{I}(R)$, both complexes $\mathrm{Hom}_{R}(M,J)$ and $\mathrm{Hom}_{R}(\mathrm{Hom}_{R}(M,I),J)$ are exact.

(C2) For any complete $R\ltimes_{\theta} M$-injective resolution $K$, and any $I\in\mathcal{I}(R)$, both complexes $p(K)$ and $\mathrm{Hom}_{R\ltimes_{\theta} M}((I,0),K)$ are exact.

\begin{prop}\label{prop:2.4}{\it{Let $R$ be a ring, $M$ an $R$-$R$-bimodule, and $\theta:M\otimes_R M\rightarrow M$ an associative $R$-$R$-bimodule homomorphism. If $(R\text{-}\mathrm{Mod},R\ltimes_{\theta} M\text{-}\mathrm{Mod},i,e,r)$ satisfies conditions $(\mathrm{C1})$ and $(\mathrm{C2})$, then the following statements hold:

$(1)$ $X\in\mathcal{GI}(R)$ if and only if $(X\oplus \mathrm{Hom}_R(M,X),\left(\begin{smallmatrix}0 & 1_{\mathrm{Hom}_R(M,X)} \\ 0& \zeta_X \end{smallmatrix}\right))\in\mathcal{GI}
(R\ltimes_{\theta} M)$.

$(2)$ Let $(X,f)\in R\ltimes_{\theta} M\text{-}\mathrm{Mod}$. Consider the following conditions:

$(i)$ $(X,f)\in\mathrm{\mathcal{GI}}(R\ltimes_{\theta} M)$.

$(ii)$ $\mathrm{Ker}f\in\mathcal{GI}(R)$, and the canonical map $\mathrm{Im}f \rightarrow \mathrm{Ker}(\zeta_{X}-\mathrm{Hom}_R(M, f))$ is an isomorphism.

$(iii)$ $\mathrm{Ker}f\in\mathrm{\mathcal{GI}}(R)$, and there exists an exact sequence
\[
X \xrightarrow{f}\mathrm{Hom}_R(M, X) \xrightarrow{\zeta_{X}-\mathrm{Hom}_R(M, f)}\mathrm{Hom}_R (M,\mathrm{Hom}_R(M, X)).
\]
Then $(i)\Rightarrow(ii)\Leftrightarrow(iii)$.
}}
\end{prop}
\begin{proof}
By (C1) and (C2), we get that $(R\text{-Mod},R\ltimes_{\theta} M\text{-Mod},i,e,r)$ is cocompatible.

(1) By Remark 4.5, both $r$ and $p$ preserve Gorenstein injective objects, and $X\in\mathcal{GI}(R)$ if and only if $r(X)\in\mathcal{GI}(R\ltimes_{\theta} M)$.

(2) Let $(X,f)\in R\ltimes_{\theta} M\text{-}\mathrm{Mod}$. By Lemma 6.1, consider the following commutative diagram
$$
\xymatrix@C=1.5em@R=1.3em{
X \ar[rr]^{f\qquad} \ar[rd]_{p(\lambda_{(X,f)})\quad\quad\quad}
& & \mathrm{Hom}_R(M, X) \ar[rrr]^{\zeta_{X}-\mathrm{Hom}_R(M, f)\quad\quad\quad}
& & &\mathrm{Hom}_R(M,\mathrm{Hom}_R(M, X)). \\
& \mathrm{Ker}(\zeta_{X}-\mathrm{Hom}_R(M,f)) \ar@{^(->}[ru]_{\quad\quad\quad p(\mu_{\mathrm{G}(X,f)})}
& & &
}
$$
Let $(X,f)\in\mathcal{GI}(R\ltimes_{\theta} M)$. By Theorem 6.2 (1) and (3), we have $\mathrm{Ker}f\in\mathcal{GI}(R)$ and there exists an exact sequence
$$
X \xrightarrow{f} \mathrm{Hom}_R(M, X) \xrightarrow{\zeta_{X}-\mathrm{Hom}_R(M, f)} \mathrm{Hom}_R(M,\mathrm{Hom}_R(M, X)).
$$
Furthermore, the above sequence is exact if and only if $\mathrm{Im}f=\mathrm{Ker}
(\zeta_{X}-\mathrm{Hom}_R(M,f))$. This completes the proof.
\end{proof}

By Definition 7.1, the ring $R\ltimes_\theta M$ coincides with the ring $R\ltimes M$ when $\theta=0$. In this case, $\zeta=0$, and hence $\mathrm{Ker}
(-\mathrm{Hom}_R(M,f))\cong\mathrm{Hom}_R(M,\mathrm{Ker}f)$. Thus, by Theorem 6.2 and Proposition 7.2, we obtain characterizations of Gorenstein injective modules over the trivial extension ring.

\begin{cor}\label{prop:2.4}{\it{
Let $R$ be a ring and $M$ an $R$-$R$-bimodule. If $(R\text{-}\mathrm{Mod},R\ltimes M\text{-}\mathrm{Mod},i,e,r)$ satisfies conditions $(\mathrm{C1})$ and $(\mathrm{C2})$, then the following statements hold:

$(1)$ $X\in\mathcal{GI}(R)$ if and only if $(X\oplus\mathrm{Hom}_{R}(M,X),\left(\begin{smallmatrix}0 & 1 \\ 0 & 0\end{smallmatrix}\right))\in\mathcal{GI}(R\ltimes M)$.

$(2)$ Let $(X,f)\in R\ltimes M\text{-}\mathrm{Mod}$. Then the following are equivalent:

$(i)$ $(X,f)\in\mathrm{\mathcal{GI}}(R\ltimes M)$.

$(ii)$ $\mathrm{Ker}f\in\mathcal{GI}(R)$, and the canonical map $\mathrm{Im}f \rightarrow \mathrm{Hom}_R(M,\ker f)$ is an isomorphism.

$(iii)$ $\mathrm{Ker}f\in\mathrm{\mathcal{GI}}(R)$, and there exists an exact sequence
\[
X \xrightarrow{f}\mathrm{Hom}_R(M, X) \xrightarrow{-\mathrm{Hom}_R(M, f)}\mathrm{Hom}_R (M,\mathrm{Hom}_R(M, X)).
\]
}}
\end{cor}

\begin{rem}\label{prop:2.4}{\it{The equivalence in Corollary 7.3 (1) and
the equivalence of (i) and (iii) in Corollary 7.3 (2) agree with parts (2) and (1), respectively, of \cite[Corollary 4.6]{LXM0-2025}. Mao assumes that $M$ is a generalized cocompatible $R$-$R$-bimodule (see \cite[Definition 4.1]{LXM0-2025}) and that $i(R)$ is a generalized cocompatible $R\ltimes M$-$R\ltimes M$-bimodule. Under conditions $(\mathrm{C1})$ and $(\mathrm{C2})$, we obtain the first equivalence from Remark 4.5 and the second from Theorem 6.2. This approach provides a common framework for characterizing Gorenstein injective modules over trivial extension rings, Morita rings with zero bimodule homomorphisms, and formal triangular matrix rings.
}}
\end{rem}

We now specialize Corollary 7.3 to Morita rings with zero bimodule homomorphisms. Mao studied Gorenstein projective and Gorenstein injective modules over these rings in \cite[Theorems~5.2~and~5.3]{LXM0-2025}, respectively. As shown in Section 3.3, such a Morita ring $\Lambda_{(0,0)}$ is a trivial extension of $A\times B$. Hence the sequence in Corollary 7.3 (2) $(iii)$ is exact if and only if both component sequences are exact. This allows us to characterize Gorenstein injective $\Lambda_{(0,0)}$-modules in terms of their two structure maps.

Let $(X,Y,f,g)$ be a $\Lambda_{(0,0)}$-module with structure maps $f: X\to\mathrm{Hom}_B(M,Y)$ and $g: Y\to\mathrm{Hom}_A(N,X)$. For the cleft coextension $((A\times B)\text{-}\mathrm{Mod},\Lambda_{(0,0)}
\text{-}\mathrm{Mod},i,e,r)$, the functors $r$, $p$ and $\mathrm{F}$ are given by
$$r(X,Y)=(X\oplus\mathrm{Hom}_{B}(M,Y),Y\oplus\mathrm{Hom}_{A}(N,X),\left(\begin{smallmatrix} 0& 1 \\ 0 & 0 \end{smallmatrix}\right),\left(\begin{smallmatrix} 0 & 1 \\ 0 & 0\end{smallmatrix})\right),$$
$$
p(X,Y,f,g)=(\mathrm{Ker}f,\mathrm{Ker}g),\quad
\mathrm{F}(X,Y)=(\mathrm{Hom}_B(M,Y),\mathrm{Hom}_A(N,X)).
$$
In view of Propositions 4.1 and 4.2, we consider the following two conditions:

(C3) For any complete $A\times B$-injective resolution $(J,K)$ and any set $S$, the four complexes $\mathrm{Hom}_B(M,K)$, $\mathrm{Hom}_A(N,J)$, $\mathrm{Hom}_B(\prod\limits_{s\in \mathcal{S}}N^+,K)$ and $\mathrm{Hom}_A(\prod\limits_{s\in \mathcal{S}}M^+,J)$ are all exact.

(C4) For any complete $\Lambda_{(0,0)}$-injective resolution $\Phi$ and any set $S$, both complexes $p(\Phi)$ and
$\mathrm{Hom}_{\Lambda_{(0,0)}}(\prod\limits_{s\in \mathcal{S}}$
$(A^+,B^+,0,0),\Phi)$ are exact.

\begin{cor}\label{prop:2.4}{\it{
Let $\Lambda_{(0,0)}=\begin{pmatrix} A & {}_A N_B \\ {}_B M_A & B \end{pmatrix}$ be a Morita ring with zero bimodule homomorphisms. If $((A\times B)\text{-}\mathrm{Mod},\Lambda_{(0,0)}\text{-}\mathrm{Mod},i,e,r)$ satisfies conditions $(\mathrm{C3})$ and $(\mathrm{C4})$, then the following statements hold:

$(1)$ $(X,Y)\in\mathcal{GI}(A\times B)$ if and only if $(X\oplus\mathrm{Hom}_{B}(M,Y),Y\oplus\mathrm{Hom}_{A}(N,X),\left(\begin{smallmatrix} 0& 1 \\ 0 & 0 \end{smallmatrix}\right),\left(\begin{smallmatrix} 0 & 1 \\ 0 & 0\end{smallmatrix})\right)\\\in\mathcal{GI}(\Lambda_{(0,0)})$.

$(2)$ Let $(X,Y,f,g)\in\Lambda_{(0,0)}\text{-}\mathrm{Mod}$. Then the following are equivalent:

$(i)$ $(X,Y,f,g) \in \mathcal{GI}(\Lambda_{(0,0)})$.

$(ii)$ $\mathrm{Ker}f \in \mathcal{GI}(A)$, $\mathrm{Ker}g \in \mathcal{GI}(B)$, and the canonical maps
$$
\mathrm{Im}f \rightarrow \mathrm{Hom}_B(M,\mathrm{Ker}g),
\quad
\mathrm{Im}g \rightarrow \mathrm{Hom}_A(N,\mathrm{Ker}f)
$$
are isomorphisms.

$(iii)$ $\mathrm{Ker} f \in \mathcal{GI}(A)$, $\mathrm{Ker} g \in \mathcal{GI}(B)$, and there exist exact sequences
\[
X \xrightarrow{f} \mathrm{Hom}_B(M,Y) \xrightarrow{-\mathrm{Hom}_B(M,g)} \mathrm{Hom}_B(M,\operatorname{Hom}_A(N,X)),
\]
\[
Y \xrightarrow{g}\mathrm{Hom}_A(N,X) \xrightarrow{-\mathrm{Hom}_A(N,f)} \mathrm{Hom}_A(N,\mathrm{Hom}_B(M,Y)).
\]
}}
\end{cor}

We now consider the case $N=0$, so that $\Lambda_{(0,0)}$ is the formal triangular matrix ring $\Lambda=\left(\begin{smallmatrix}A&0\\ {}_B M_A&B\end{smallmatrix}\right)$. A left $\Lambda$-module $(X,Y,f)$ has a single structure map $f:X\rightarrow\mathrm{Hom}_{B}(M,Y)$. In this case, the first sequence in Corollary 7.5 (2) $(iii)$ reduces to $X\xrightarrow{f}\mathrm{Hom}_{B}(M,Y)\rightarrow0$,
and the second is automatically exact. Thus, the exactness condition reduces to the surjectivity of $f$.

For the cleft coextension $((A\times B)\text{-}\mathrm{Mod},\Lambda
\text{-}\mathrm{Mod},i,e,r)$ in Remark 3.2, we have $p(X,Y,f)=(\mathrm{Ker}f,Y)$. Proposition 4.6 and Theorem 6.2 now yield the following characterization.

\begin{cor}\label{prop:2.4}{\it{
Let $\Lambda = \begin{pmatrix} A & 0 \\ {}_B M_A & B \end{pmatrix}$ be a formal triangular matrix ring. Assume that $M$ is a cocompatible $B$-$A$-bimodule. Then the following statements hold:

$(1)$ $(X,Y)\in\mathcal{GI}(A\times B)$ if and only if $(X\oplus\mathrm{Hom}_{B}(M,Y),Y,(0,1))
\in\mathcal{GI}(\Lambda)$.

$(2)$ Let $(X,Y,f)\in\Lambda\text{-}\mathrm{Mod}$. Then the following are equivalent:

$(i)$ $(X,Y,f)\in\mathcal{GI}(\Lambda)$.

$(ii)$ $\mathrm{Ker}f\in\mathcal{GI}(A)$, $Y\in\mathcal{GI}(B)$, and the canonical map $\mathrm{Im}f\rightarrow\mathrm{Hom}_B(M,Y)$ is an isomorphism.

$(iii)$ $\mathrm{Ker}f\in\mathcal{GI}(A)$, $Y\in\mathcal{GI}(B)$, and $f$ is an epimorphism.
}}
\end{cor}

\begin{proof}
It follows from Remark 4.5, Proposition 4.6 and Theorem 6.2.
\end{proof}

We conclude this subsection by applying Corollary 7.6 (2) to characterize the Gorenstein injective modules over the formal triangular matrix rings considered in Examples 4.7-4.9.

\begin{exa}\label{rem:6.4}{\rm{Let $R$ be a ring. Consider the formal triangular matrix ring $\Lambda={\begin{pmatrix}R&0\\R&R\end{pmatrix}}$. By Example 4.7, ${}_R R_R$ is a cocompatible $R$-$R$-bimodule. By Corollary 7.6 (2), for any left $\Lambda$-module $(X,Y,f)$, we have that $(X,Y,f)\in\mathcal{GI}(\Lambda)$ if and only if $\mathrm{Ker}f\in\mathcal{GI}(R)$, $Y\in\mathcal{GI}(R)$, and $f$ is an epimorphism.
}}
\end{exa}

\begin{exa}\label{rem:6.4}{\rm{Let $k$ be a field and $A=k[x]/(x^2)$. Consider the formal triangular matrix ring $\Lambda={\begin{pmatrix}A&0\\_kA_A&k\end{pmatrix}}$. By Example 4.8, ${}_k A_A$ is a cocompatible $k$-$A$-bimodule, $\mathcal{GI}(k)=k\text{-}\mathrm{Mod}$ and $\mathcal{GI}(A)=A\text{-}\mathrm{Mod}$.
By Corollary 7.6 (2), for any left $\Lambda$-module $(X,Y,f)$, we have that $(X,Y,f)\in\mathcal{GI}(\Lambda)$ if and only if $f$ is an epimorphism.
}}
\end{exa}

\begin{exa}\label{rem:6.4}{\rm{Consider the formal triangular matrix ring $\Lambda={\begin{pmatrix}A&0\\_k(e_1A)_{A}&k\end{pmatrix}}$ in Example 4.9, where  ${}_k(e_{1}A)_A$ is a cocompatible $k$-$A$-bimodule. By Example 4.9, $\mathcal{GI}(k)=k\text{-}\mathrm{Mod}$ and $\mathcal{GI}(A)=
\mathrm{Add}(I_1\oplus I_2\oplus I_3\oplus V\oplus S_1\oplus S_3)$.
By Corollary 7.6 (2), for any left $\Lambda$-module $(X,Y,f)$, we have that $(X,Y,f)\in\mathcal{GI}(\Lambda)$ if and only if $\mathrm{Ker}f\in\mathrm{Add}(I_1\oplus I_2\oplus I_3\oplus V\oplus S_1\oplus S_3)$ and $f$ is an epimorphism.
}}
\end{exa}

\vskip.2cm
{\bf 7.2. Applications to polynomial rings}

In this subsection, we study Gorenstein injective modules over the polynomial ring \(R[x]\) from the perspective of cleft coextensions. Recall from Section 3.4 that there is a cleft coextension $(R\text{-}\mathrm{Mod},R[x]\text{-}\mathrm{Mod},i,e,r)$, which is cocompatible by Example 5.4. Thus, Theorem 6.2 applies to this setting.

Furthermore, by \cite[Remark 2.7 (2)]{AB-2000} and the
dual of \cite[Theorem 2.6]{AB-2000}, we have an equivalence of categories
$$R[x]\text{-}\mathrm{Mod}\simeq\mathrm{F}\rtimes_\zeta R\text{-}\mathrm{Mod},$$
where $\mathrm{F}:R\text{-}\mathrm{Mod}\rightarrow R\text{-}\mathrm{Mod}$ is the endofunctor defined in Section 3.4, given by $\mathrm{F}(X)=X^{\mathbb N}/\{(x,0,0,\dots)\mid x\in X\}$ for any $X\in R\text{-}\mathrm{Mod}$, and $\zeta:\mathrm{F}\to\mathrm{F}^2$ is the coassociative natural transformation induced by the above cleft coextension as described in Section 6.

Let $(X,f)\in R[x]\text{-}\mathrm{Mod}$. By (2.1), we obtain an exact sequence
$$0\rightarrow(X,f)\xrightarrow{\mu_{(X,f)}}re(X,f)\xrightarrow{\lambda_{(X,f)}}\mathrm{G}(X,f)
\rightarrow0.$$
By the adjunction isomorphism $\mathrm{Hom}_{R}(X,X)\cong\mathrm{Hom}_{R[x]}((X,f),(X^{\mathbb{N}},v))$, we can calculate that $\mu_{(X,f)}=\left(\begin{smallmatrix}1_X\\f\\f^{2}\\ \vdots\end{smallmatrix}
\right)$. Consider the following commutative diagram with exact rows
$$
\xymatrix@C=3em@R=2.5em{
0 \ar[r] & X \ar[r]^{\mu_{(X,f)}} \ar[d]^{f} & X^{\mathbb{N}} \ar[r]^{\pi\qquad} \ar[d]^{v} & X^{\mathbb{N}}/\mathrm{Im}\mu_{(X,f)} \ar[r] \ar@{-->}[d]^{\overline{v}} & 0 \\0 \ar[r] & X \ar[r]^{\mu_{(X,f)}} & X^{\mathbb{N}} \ar[r]^{\pi\qquad} & X^{\mathbb{N}}/\mathrm{Im}\mu_{(X,f)} \ar[r] & 0,
}
$$
where $\mathrm{Im}\mu_{(X,f)}=\{(x,f(x),f^{2}(x),\cdots)\mid x\in X\}$.
We obtain an exact sequence
$$
0 \to (X,f) \xrightarrow{\mu_{(X,f)}} (X^{\mathbb{N}},v) \xrightarrow{\pi} (X^{\mathbb{N}}/\mathrm{Im}\mu_{(X,f)},\overline{v}) \to 0$$
in $R[x]\text{-}\mathrm{Mod}$ with $\pi v=\overline{v}\pi$.
For convenience, we write $Y=X^{\mathbb{N}}/\mathrm{Im}\mu_{(X,f)}$.
By Lemma 2.3 (4), we have $\lambda_{(X,f)}=\pi$ and $\mathrm{G}(X,f)=
(Y,\overline{v})$.
Consider the following exact sequence
$$
\xymatrix@C=1.3em@R=1.4em{
0 \ar[r] & (X,f) \ar[r]^{\mu_{(X,f)}} & (X^{\mathbb{N}},v) \ar[rr]^{\widetilde{\alpha}_{(X,f)}} \ar@{->>}[rd]_{\pi} & & (Y^{\mathbb{N}},v_1) \ar[rr]^{\widetilde{\beta}_{(X,f)}} \ar@{->>}[rd]_{\pi_{1}} & & re\mathrm{G}^{2}(X,f)\ar[r] & \cdots,\\
& & & (Y,\overline{v}) \ar@{^(->}[ru]^{\mu_{(Y,\overline{v})}} && (Y^{\mathbb{N}}/\mathrm{Im}\mu_{(Y,\overline{v})},\overline{\overline{v}}) \ar@{^(->}[ru]^{\mu_{(Y^{\mathbb{N}}/\mathrm{Im}\mu_{(Y,\overline{v})},\overline{\overline{v}})}} & &
}
$$
where $\mu_{(Y,\overline{v})}=\left(\begin{smallmatrix}1\\ \overline{v}\\ \overline{v}^{2}\\ \vdots\end{smallmatrix}\right)$, $\mu_{(Y^{\mathbb{N}}/\mathrm{Im}\mu_{(Y,\overline{v})},\overline{\overline{v}})}=
\left(\begin{smallmatrix}1\\ \overline{\overline{v}}\\ \overline{\overline{v}}^{2}\\ \vdots\end{smallmatrix}\right)$, $re\mathrm{G}^{2}(X,f)=((Y^{\mathbb{N}}/\mathrm{Im}\mu_{(Y,\overline{v})})^{\mathbb{N}},v_2)$, and $\pi_1$ satisfies the following commutative diagram
$$
\xymatrix@C=3em@R=2.5em{
0 \ar[r] & Y \ar[r]^{\mu_{(Y,\overline{v})}} \ar[d]^{\overline{v}} & Y^{\mathbb{N}} \ar[r]^{\pi_1\qquad} \ar[d]^{v_{1}} & Y^{\mathbb{N}}/\mathrm{Im}\mu_{(Y,\overline{v})} \ar[r] \ar@{-->}[d]^{\overline{\overline{v}}} & 0 \\0 \ar[r] & Y \ar[r]^{\mu_{(Y,\overline{v})}} & Y^{\mathbb{N}} \ar[r]^{\pi_1\qquad} & Y^{\mathbb{N}}/\mathrm{Im}\mu_{(Y,\overline{v})} \ar[r] & 0.
}
$$
We further obtain the following complex
$$
\xymatrix@C=2.5em@R=2em{
0 \ar[r] & \mathrm{Ker}f \ar[r]^{\quad p(\mu_{(X,f)})} & X \ar[rr]^{\alpha_{(X,f)}} \ar@{->}[rd]_{p(\pi)} & & Y \ar[rr]^{\beta_{(X,f)}} \ar@{->}[rd]_{p(\pi_1)} & & Y^{\mathbb{N}}/\mathrm{Im}\mu_{(Y,\overline{v})} \ar[r] & \cdots.\\
& & & \mathrm{Ker}\overline{v} \ar@{^(->}[ru]^{p(\mu_{(Y,\overline{v})})} && \mathrm{Ker}\overline{\overline{v}} \ar@{^(->}[ru]^{p(\mu_{(Y^{\mathbb{N}}/\mathrm{Im}\mu_{(Y,\overline{v})},\overline{\overline{v}})})} & &
}
$$
Then we have
$$\alpha_{(X,f)}=p(\mu_{(Y,\overline{v})})p(\pi)=p(\left(\begin
{smallmatrix}1\\ \overline{v}\\ \overline{v}^{2}\\ \vdots\end{smallmatrix}\right)\pi)=p\left(\begin
{smallmatrix}\pi\\ \pi v\\ \pi v^{2}\\ \vdots\end{smallmatrix}\right)$$
and
$$\beta_{(X,f)}=p(\mu_{(Y^{\mathbb{N}}/\mathrm{Im}\mu_{(Y,\overline{v})},\overline{\overline{v}})})
p(\pi_1)=p(\left(\begin{smallmatrix}1\\ \overline{\overline{v}}\\ \overline{\overline{v}}^{2}\\ \vdots\end{smallmatrix}\right)\pi_1)=p\left(\begin{smallmatrix}\pi_1\\ \pi_1v_{1}\\ \pi_1v_{1}^{2}\\ \vdots\end{smallmatrix}\right).$$

Next, with the notation fixed above, we give the following criterion for Gorenstein injectivity over polynomial rings.

\begin{cor}\label{prop:2.4}{\it{
Let $R[x]$ be a polynomial ring. Then the following statements hold:

$(1)$ $X\in\mathcal{GI}(R)$ if and only if $(X^{\mathbb{N}},v)\in\mathcal{GI}(R[x])$.

$(2)$ Let $(X,f)\in R[x]\text{-}\mathrm{Mod}$. Consider the following conditions:

$(i)$ $(X,f)\in\mathrm{\mathcal{GI}}(R[x])$.

$(ii)$ $\mathrm{Ker}f\in\mathcal{GI}(R)$, and $f$ is an epimorphism.

$(iii)$ $\mathrm{Ker}f\in\mathrm{\mathcal{GI}}(R)$, and there exists an exact sequence
$$
X \xrightarrow{\alpha_{(X,f)}}X^{\mathbb{N}}/\mathrm{Im}\mu_{(X,f)}\xrightarrow{\beta_{(X,f)}}Y^
{\mathbb{N}}/\mathrm{Im}\mu_{(Y,\overline{v})}.
$$
Then $(i)\Rightarrow(ii)\Leftrightarrow(iii)$.
}}
\end{cor}
\begin{proof}
(1) Since $(R\text{-}\mathrm{Mod},R[x]\text{-}\mathrm{Mod},i,e,r)$ is cocompatible by Example 5.4, it follows from Remark 4.5.

(2) Let $(x_1,x_2,x_3,\cdots)\in\mathrm{Ker}v$. Then $v(x_1,x_2,x_3,\cdots)=(x_2,x_3,x_4,\cdots)=(0,0,0,\cdots)$, and hence $\mathrm{Ker}v=\{(x,0,0,\cdots)\mid x\in X\}$. Thus $\mathrm{Ker}v\cong X$.
Let $(x'_1,x'_2,x'_3,\cdots)\in X^{\mathbb{N}}$. Then there is an element $(x',x'_1,x'_2,x'_3,\cdots)\in X^{\mathbb{N}}$ such that $v(x',x'_1,x'_2,x'_3,\cdots)=(x'_1,x'_2,x'_3,\cdots)$. Then $v$ is an epimorphism.
Consider the following commutative diagram
$$
\xymatrix@C=3em@R=2.5em{
 &0 \ar[d]_{}  &0 \ar[d]_{}  &0 \ar[d]_{}  &\\
   0 \ar[r]^{}   &\mathrm{Ker}f \ar[d]_{} \ar[r]^{~p(\mu_{(X,f)})}  & X \ar[d]_{} \ar[r]^{p(\pi)}  & \mathrm{Ker}\overline{v} \ar[d]_{} \\
0 \ar[r] & X \ar[r]^{\mu_{(X,f)}} \ar[d]^{f} & X^{\mathbb{N}} \ar[r]^{\pi\qquad} \ar[d]^{v} & X^{\mathbb{N}}/\mathrm{Im}\mu_{(X,f)} \ar[r] \ar[d]_{\overline{v}} & 0 \\0 \ar[r] & X \ar[r]^{\mu_{(X,f)}} & X^{\mathbb{N}} \ar[r]^{\pi\qquad}\ar[d]_{} & X^{\mathbb{N}}/\mathrm{Im}\mu_{(X,f)} \ar[r] & 0.\\
&&0
}
$$
By the snake lemma, we obtain that $f$ is an epimorphism if and only if $p(\pi)$ is an epimorphism. It immediately follows from Theorem 6.2.
\end{proof}

\begin{rem}\label{prop:2.4}{\it{The result in Corollary 7.10 (1) and the implication $(i)\Rightarrow(ii)$ in Corollary 7.10 (2) correspond to \cite[Theorem 3.1 (1)]{LXM1-2026} and \cite[Corollary 3.2]{LXM1-2026}, respectively. Corollary 7.10 investigates Gorenstein injective modules within the framework of the cocompatible cleft coextension $(R\text{-}\mathrm{Mod},R[x]\text{-}\mathrm{Mod},i,e,r)$. In particular, this result yields an equivalent characterization of part $(ii)$ of Corollary 7.10 (2). Furthermore, it recovers and supplements \cite[Theorem 3.1 (1)]{LXM1-2026}.
}}
\end{rem}

In Theorem 6.2, (3) implies (1) when the natural transformation $\zeta$ is zero. However, the following example shows that the
implication $(iii)\Rightarrow (i)$ in Corollary 7.10 (2) fails for every ring $R$.

\begin{exa}\label{rem:6.4}{\rm{Let $R$ be a ring. Set $M=(R,1_R)\in R[x]\text{-}\mathrm{Mod}$. Define a ring homomorphism
$$
\begin{aligned}
\varepsilon:R[x]&\longrightarrow R,\\
g(x)&\longmapsto g(1).
\end{aligned}
$$
Clearly, $\varepsilon$ is surjective. Moreover, $\mathrm{Ker}\varepsilon=\{g(x)\in R[x]\mid g(1)=0\}=(x-1)$. Hence we have an exact sequence
$$0\rightarrow (x-1)\rightarrow R[x]\rightarrow R\rightarrow 0.$$
So we obtain $R[x]/(x-1)\cong R$. It follows from \cite[Theorem 2.2]{LXM-2026} that $M\cong R[x]/(x-1)$.

On the one hand, since $1_R$ is an epimorphism and $\mathrm{Ker}1_R=0\in\mathcal{GI}(R)$, we know that $M$ satisfies $(ii)$. By the equivalence $(ii)\Leftrightarrow(iii)$ established in Corollary 7.10 (2), we further know that $M$ also satisfies $(iii)$.
On the other hand, we show that $M$ does not satisfy $(i)$. Suppose that $M$ is a Gorenstein injective $R[x]$-module. Then there exists an epimorphism $\alpha:I\rightarrow M$ with $I$ an injective $R[x]$-module. Since $x-1$ is a monic polynomial, multiplication by $x-1$ induces a monomorphism $R[x]\xrightarrow{\cdot(x-1)}R[x]$. Since $I$ is injective and $\mathrm{Hom}_{R[x]}(R[x],I)\cong I$, we deduce that $I\xrightarrow{\cdot(x-1)}I$ is an epimorphism. Since $\alpha$ is an $R[x]$-homomorphism, we easily check that the following diagram commutes
$$
\xymatrix@C=2em@R=2em{
I \ar@{->>}[r]^{\alpha} \ar@{->>}[d]_{\cdot(x-1)}
& M \ar[d]^{\cdot(x-1)}\\
I \ar@{->>}[r]^{\alpha}
& M.
}
$$
We get that $M\xrightarrow{\cdot(x-1)}M$ is also an epimorphism. However, since $M\cong R[x]/(x-1)$, the action of $x-1$ on $M$ is zero. Consequently, $M=(x-1)M=0$. This is a contradiction. Therefore, $M\notin\mathrm{\mathcal{GI}}(R[x])$. In conclusion, $(iii)$ does not imply $(i)$.
}}
\end{exa}

\begin{fact}\label{prop:2.4}{\it{For any ring $R$, the natural transformation $\zeta:\mathrm{F}\rightarrow\mathrm{F}^2$ associated with the cleft coextension $(R\text{-}\mathrm{Mod},R[x]\text{-}\mathrm{Mod},i,e,r)$ is nonzero.
}}
\end{fact}
\begin{proof} If $\zeta=0$, then by Theorem 6.2, $(iii)$ would imply $(i)$ in Corollary 7.10 (2). This contradicts Example 7.12. Hence, $\zeta\neq0$.
\end{proof}

Finally, Example 7.12 shows that the assumption $\zeta=0$ in the implication (3) $\Rightarrow$ (1) of Theorem 6.2 cannot be omitted in general.

\begin{center}{\bf{Acknowledgments}}\end{center}
The authors sincerely thank the referee for the valuable comments and suggestions. The third author thanks Yongyun Qin for her help.
This work was supported by the National Natural Science Foundation of China
(Nos. 11901463, 12361007) and Funds for Innovative Fundamental Research Group Project of Gansu Province (No. 23JRRA684).

\end{document}